\documentclass[a4paper,reqno,12pt]{amsart}
\usepackage[T1]{fontenc}
\usepackage{lmodern,amsmath,amssymb,amsfonts,mathrsfs,bm}
\usepackage{geometry,microtype,array,booktabs}
\usepackage[all]{xy}
\usepackage[colorlinks=true,linkcolor=blue,citecolor=blue,urlcolor=blue]{hyperref}
\numberwithin{equation}{section}
\newtheorem{theorem}{Theorem}[section]
\newtheorem{proposition}[theorem]{Proposition}
\newtheorem{lemma}[theorem]{Lemma}
\newtheorem{corollary}[theorem]{Corollary}
\theoremstyle{definition}
\newtheorem{definition}[theorem]{Definition}
\newtheorem{remark}[theorem]{Remark}

\newcommand{\F}{\mathcal F}
\newcommand{\T}{\mathcal T}
\newcommand{\M}{\mathcal M}
\newcommand{\A}{\mathcal A}
\newcommand{\E}{\mathcal E}
\newcommand{\K}{\mathcal K}
\newcommand{\B}{\mathcal B}
\newcommand{\id}{\operatorname{id}}
\newcommand{\Hom}{\operatorname{Hom}}
\newcommand{\End}{\operatorname{End}}
\newcommand{\Ker}{\operatorname{Ker}}
\newcommand{\Coker}{\operatorname{Coker}}
\newcommand{\modu}{\operatorname{mod}}
\newcommand{\Ac}{\operatorname{Ac}}
\newcommand{\proj}{\operatorname{proj}}
\newcommand{\iso}{\mathrm{iso}}
\newcommand{\Par}{\mathcal P}
\newcommand{\Sol}{\mathcal S}
\newcommand{\Ext}{\operatorname{Ext}}
\newcommand{\add}{\operatorname{add}}
\newcommand{\rad}{\operatorname{rad}}
\newcommand{\ann}{\operatorname{ann}}
\newcommand{\Cone}{\operatorname{Cone}}
\title[Realization criteria in higher homological algebra]{Realization criteria in higher homological algebra}
\author{Jing He and Jin He}

\address{School of Mathematics and Statistics,
Hunan University of Technology and Business, 410205  Changsha, Hunan, P. R. China}
\email{jinghe1003@163.com}

\address{School of Mathematics and Statistics, Hunan University of Technology and Business, 410205  Changsha, Hunan, P. R. China}
\email{hejinmath@163.com}

\date{}
\makeatletter
\@namedef{subjclassname@2020}{\textup{2020} Mathematics Subject Classification}
\makeatother
\hypersetup{pdftitle={Realization criteria in higher homological algebra},pdfauthor={Jing He and Jin He}}
\begin{document}
\begin{abstract}
We establish a descent criterion for realizing a $d$-exact category as a $d$-cluster tilting subcategory of an exact category. For a weakly idempotent complete $(d+2)$-angulated category, we develop a reconstruction method that yields a necessary and sufficient condition for triangulated realizability and a classification of the ambient triangulated categories up to triangle equivalence. As an application, we give negative answers to three questions of Kvamme on the existence and uniqueness of realizations in higher homological algebra.
\end{abstract}
\maketitle
\enlargethispage{2pt}

\section{Introduction}\label{sec:introduction}

Let $\M$ be a $2$-cluster tilting subcategory of an exact category. Suppose that the four objects $M_i$ in the short exact sequences
$$
0\longrightarrow M_3\longrightarrow M_2\longrightarrow K\longrightarrow0\hspace{3mm}
\mbox{and}\hspace{3mm}
0\longrightarrow K\longrightarrow M_1\longrightarrow M_0\longrightarrow0
$$
belong to $\M$. Splicing these sequences gives an admissible $2$-exact sequence in $\M$, although $K$ need not belong to $\M$. Similarly, when two triangles are joined to form a $4$-angle, their common object may lie outside the cluster tilting subcategory. In both cases the higher structure records the composite through an object that no longer appears in the sequence. How much of the ambient category can one recover from this structure?

For any positive integer $d$, a $d$-cluster tilting subcategory of an exact category inherits a $d$-exact structure by the work of Jasso \cite{Jasso} and Kvamme \cite{Kvamme}. In a triangulated category, a $d$-cluster tilting subcategory $\F$ with $\F[d]=\F$ inherits a $(d+2)$-angulation with suspension functor $[d]$ by a theorem of Geiss, Keller and Oppermann \cite{GKO}. The converse problem asks whether a given $d$-exact or $(d+2)$-angulated category arises in this way with its prescribed structure.

Kvamme \cite[Theorems~A and~B]{Kvamme} proved that every weakly idempotent complete $d$-exact category admits a realization in a weakly idempotent complete exact category, unique up to exact equivalence. He also proved that every weakly idempotent complete algebraic $(d+2)$-angulated category admits an algebraic triangulated realization. These results led him to ask three questions \cite[Introduction, Questions~1--3]{Kvamme}. Does every $d$-exact category admit an exact realization? Does every weakly idempotent complete $(d+2)$-angulated category admit a triangulated realization? When such a realization exists, is the ambient category unique up to triangle equivalence?

The first question is one of descent. Let $\M$ be a $d$-exact category. Kvamme's theorem realizes its weak idempotent completion $\widehat\M$ in $\E=\E(\widehat\M)$. If $\M$ admits a realization in $\B$, then $\widehat\B$ is equivalent to $\E$ compatibly with the embeddings of $\widehat\M$ \cite[Proposition~2.3 and Corollary~6.9]{Kvamme}. Thus it suffices to seek a realization of $\M$ among the extension-closed subcategories of $\E$.

\begin{theorem}[see Theorem~\ref{thm:descent}]\label{thm:intro-exact}
A $d$-exact category $\M$ admits an exact realization if and only if there is a full additive subcategory $\B\subseteq\E$ closed under extensions such that $\B\cap\widehat\M=\M$ and, for every $A\in\E$, there is an object $M_A\in\M$ with $A\oplus M_A\in\B$. In this case $\B$ itself is an exact realization of $\M$.
\end{theorem}

The descent criterion relies on the uniqueness of the ambient exact category after weak idempotent completion. In the triangulated case, a $(d+2)$-angulated category need not determine even the underlying additive category of a realization. We therefore first reconstruct the possible additive categories and then determine which of them admit a triangulation inducing the prescribed angles.

Let $\F$ be a weakly idempotent complete $(d+2)$-angulated category with $d\geq2$. In any realization, start with $\F$ and at each step take cones of maps from objects already obtained to objects of $\F$. After $d-1$ steps this gives every ambient object up to isomorphism \cite[Theorem~1.3.7]{JM}. The problem is to recover the morphisms between these cones and their compositions.

We show that at each step the full subcategory of cones is equivalent to a square zero extension of a quotient of an arrow category. The preceding step and the inclusion of $\F$ determine both the quotient and the kernel bimodule. Varying the extensions therefore accounts for all possible underlying additive categories.

For each candidate we consider possible suspensions on its idempotent completion and connecting maps for the angles. Let $b$ denote the resulting additive data, as specified in Section~\ref{sec:realization}. Using Heller's correspondence \cite{Heller} and the octahedral criterion of D\'iaz Cabrera and Muro \cite{DCM}, we express two requirements by a single additive equation $\Phi_b(\delta)=\beta_b$ in a natural transformation $\delta$ (see \eqref{eq:obstruction-map} and \eqref{eq:obstruction-class}). The sequences supporting the cones and the given angles must be distinguished triangles, and the octahedral axiom must hold.

\begin{theorem}[see Theorems~\ref{thm:realization} and~\ref{thm:linear}]\label{thm:intro}
The category $\F$ admits a triangulated realization if and only if, for some $b$, the equation $\Phi_b(\delta)=\beta_b$ has a solution $\delta$ which is a natural isomorphism. The resulting triangulation on the idempotent completion restricts to the reconstructed category, and every realization arises in this way.
\end{theorem}

Different choices can give equivalent ambient categories. Since the third question concerns the ambient categories themselves, the equivalence need not preserve the chosen embeddings of $\F$.

\begin{theorem}[see Theorem~\ref{thm:unmarked}]\label{thm:intro-comparison}
Two realizations have triangle equivalent ambient categories if and only if an additive equivalence between the reconstructed categories, together with a natural isomorphism intertwining the suspensions on their idempotent completions, carries one solution $\delta$ to the other.
\end{theorem}

As an application, we answer all three questions of Kvamme in the negative (see Corollary~\ref{thm:three-answers}). For each $d\geq2$ we construct a $d$-exact category for which descent fails. On a single idempotent complete additive category we exhibit two $4$-angulations with different suspensions, only one of which admits a triangulated realization. Finally, we construct two additively inequivalent realizations of the standard $5$-angulation on the category of finitely generated projective $\mathbb Z/4$-modules. The cone of $2:\mathbb Z/4\to\mathbb Z/4$ has endomorphism ring $\mathbb F_2[t]/(t^2)$ in one realization and $\mathbb Z/4$ in the other.

The paper is organized as follows. In Section~\ref{sec:descent}, we prove the descent criterion. In Section~\ref{sec:relative}, we reconstruct the possible additive categories. In Section~\ref{sec:realization}, we classify the compatible triangulated realizations up to triangle equivalence. In Section~\ref{sec:examples}, we prove uniqueness in the semisimple case and develop the invariants used in the counterexamples of Section~\ref{sec:applications}.

\section{A criterion for exact realizations}\label{sec:descent}

Throughout the paper, $d$ is a positive integer. We work with essentially small additive categories and enlarge the universe when forming functor categories. Subcategories are full and closed under isomorphisms and finite direct sums. We write $\mathcal C(X,Y)$ for the group of morphisms from $X$ to $Y$ and compose morphisms from right to left.

Let $\M$ be a subcategory of an exact category $\B$. We call the distinguished short exact sequences in $\B$ conflations and their first and second maps inflations and deflations, respectively. A right $\M$-approximation of $B\in\B$ is a morphism $M\to B$ with $M\in\M$ through which every morphism from an object of $\M$ to $B$ factors. Left approximations are defined dually. A subcategory $\M$ is functorially finite if every object has both approximations.

Following Kvamme \cite[Definition~2.1]{Kvamme}, a functorially finite subcategory $\M$ of $\B$ is $d$-cluster tilting if it is generating and cogenerating and satisfies
$$
\begin{aligned}
\M&=\{B\in\B:\Ext^i_{\B}(\M,B)=0\text{ for }1\leq i<d\}\\
  &=\{B\in\B:\Ext^i_{\B}(B,\M)=0\text{ for }1\leq i<d\}.
\end{aligned}
$$
Here $\Ext^i_{\B}$ denotes Yoneda extensions. The generating and cogenerating conditions mean that every object of $\B$ admits a deflation from an object of $\M$ and an inflation into an object of $\M$, respectively.

Recall that a sequence $X_{d+1}\to X_d\to\cdots\to X_0$ in an additive category $\M$ is $d$-exact if, for every $T\in\M$, both sequences
$$
\begin{aligned}
0&\longrightarrow\M(T,X_{d+1})\longrightarrow\M(T,X_d)
\longrightarrow\cdots\longrightarrow\M(T,X_0),\\
0&\longrightarrow\M(X_0,T)\longrightarrow\M(X_1,T)
\longrightarrow\cdots\longrightarrow\M(X_{d+1},T)
\end{aligned}
$$
are exact. A $d$-exact structure specifies the admissible $d$-exact sequences in the sense of Jasso \cite[Definition~4.2]{Jasso}. An exact realization of $\M$ is an equivalence of $d$-exact categories from $\M$ to a $d$-cluster tilting subcategory of an exact category $\B$. For the induced $d$-exact structure, we take the complexes in the subcategory that are acyclic in $\B$ and close this class under homotopy equivalence \cite[Theorem~8.1 and Remark~8.3]{Kvamme}.

An additive category $\mathcal C$ is weakly idempotent complete if every split epimorphism has a kernel, or equivalently if every split monomorphism has a cokernel. Write $\widehat{\mathcal C}$ for its weak idempotent completion. For every $U\in\widehat{\mathcal C}$ there is a $V\in\mathcal C$ with $U\oplus V\in\mathcal C$.

Now let $\M$ be a $d$-exact category and equip $\widehat\M$ with its canonical $d$-exact structure. We identify $\widehat\M$ with its $d$-cluster tilting image in the weakly idempotent complete exact category $\E=\E(\widehat\M)$ of Kvamme \cite[Definition~5.1 and Theorem~5.3]{Kvamme}. If $\M$ has an exact realization in $\B$, then $\widehat\B$ is equivalent to $\E$ compatibly with the embeddings of $\widehat\M$ \cite[Proposition~2.3 and Corollary~6.9]{Kvamme}. Kvamme \cite[proof of Theorem~8.1]{Kvamme} also established the necessity of the second condition below. The converse rests on the fact that the same complements can be used to construct admissible approximations in $\B$.

\begin{theorem}[Descent criterion]\label{thm:descent}
The category $\M$ admits an exact realization if and only if there is a full additive subcategory $\B\subseteq\E$ which is closed under extensions and satisfies the following conditions.
\begin{enumerate}
\item $\B\cap\widehat\M=\M$.
\item For every $A\in\E$, there is an $M_A\in\M$ with $A\oplus M_A\in\B$.
\end{enumerate}
Equivalently, choose an object $M_A\in\M$ for each isomorphism class $A\in\E$, and let $\B(M_-)$ be the closure of
$$
\M\cup\{A\oplus M_A:A\in\E\}
$$
under isomorphisms, finite direct sums and middle terms of conflations. Then $\M$ is realizable if and only if the choices can be made so that
\begin{equation}\label{eq:descent}
\B(M_-)\cap\widehat\M=\M.
\end{equation}
Here $M_-$ denotes the family $(M_A)_{A\in\E}$. Direct summands are not added when forming $\B(M_-)$.
\end{theorem}
\begin{proof}
Suppose first that $\M$ is $d$-cluster tilting in an exact category $\B$. By Kvamme \cite[Proposition~2.3]{Kvamme}, $\widehat\M$ is $d$-cluster tilting in $\widehat\B$. The uniqueness statement of Kvamme \cite[Corollary~6.9]{Kvamme} gives an exact equivalence $\widehat\B\simeq\E$ compatible with the embeddings of $\widehat\M$. After this identification, we have a commutative diagram of fully faithful functors
$$
\xymatrix@C=32pt@R=18pt{
\M \ar@{^{(}->}[r] \ar@{^{(}->}[d] & \B \ar@{^{(}->}[d] \\
\widehat\M \ar@{^{(}->}[r] & \E\simeq\widehat\B.
}
$$
Thus $\B$ is closed under extensions in $\E$. Weak idempotent completion preserves Yoneda extension groups between old objects, as recalled by Kvamme \cite[Section~2.1, pp.~10--11]{Kvamme}. Since every object of $\widehat\M$ is a summand of an object of $\M$, the cluster tilting orthogonality equalities give $\B\cap\widehat\M=\M$.

The complement property proved by Kvamme \cite[proof of Theorem~8.1, first claim]{Kvamme} gives, for every $A\in\widehat\B$, an object $M_A\in\M$ with $A\oplus M_A\in\B$. This proves the second condition.

Conversely, we give $\B$ its induced exact structure. The second condition implies $\widehat\B=\E$ as exact categories. To see the assertion about exact structures, stabilize the end terms of any conflation in $\E$ by objects of $\M$ so that they lie in $\B$. Adding the corresponding split conflations places both end terms, and hence the middle term, in $\B$. The original conflation is a direct summand of this conflation in the completion. Consequently, extension groups in $\B$ agree with those in $\E$. Orthogonality to $\M$ is equivalent to orthogonality to $\widehat\M$, so the first condition gives both required $d$-cluster tilting orthogonality equalities in $\B$.

We verify admissible approximations. For $B\in\B$, choose in $\E$ a right $\widehat\M$-approximation which is a deflation, say $C_0\twoheadrightarrow B$, with kernel $K$. Choose $M_1\in\M$ such that $C_0\oplus M_1\in\M$. Apply the second condition to $K\oplus M_1$ and obtain $M_2\in\M$ with $K\oplus M_1\oplus M_2\in\B$. Put $M'=M_1\oplus M_2$. The stabilization is displayed in the following commutative diagram, whose rows are conflations in $\E$.
$$
\xymatrix@C=12pt@R=18pt{
0\ar[r]&K\ar[r]\ar[d]&C_0\ar[r]^-p\ar[d]&B\ar[r]\ar@{=}[d]&0\\
0\ar[r]&K\oplus M'\ar[r]&C_0\oplus M'\ar[r]^-{(p,0)}&B\ar[r]&0
}
$$
The first two vertical maps are the direct sum inclusions. Every term in the bottom row belongs to $\B$, and its middle term belongs to $\M$. Hence the bottom row is a conflation in $\B$ whose deflation is a right $\M$-approximation. For the dual construction, take an inflation $q:B\rightarrowtail C^0$ which is a left $\widehat\M$-approximation, and let $L$ be its cokernel in $\E$. Choose $N_1,N_2\in\M$ so that $C^0\oplus N_1\in\M$ and $L\oplus N_1\oplus N_2\in\B$, and put $N'=N_1\oplus N_2$. We obtain the commutative diagram
$$
\xymatrix@C=12pt@R=18pt{
0\ar[r]&B\ar[r]^-q\ar@{=}[d]&C^0\ar[r]\ar[d]&L\ar[r]\ar[d]&0\\
0\ar[r]&B\ar[r]_-{\binom{q}{0}}&C^0\oplus N'\ar[r]&L\oplus N'\ar[r]&0.
}
$$
The bottom row is a conflation in $\B$, and its inflation is a left $\M$-approximation. Hence $\M$ is $d$-cluster tilting in $\B$.

It remains to identify the induced $d$-exact structure. The second condition supplies a complement in $\M$ for every internal cycle of an admissible sequence. We can therefore apply the stabilization result of Kvamme \cite[proof of Theorem~8.1, second claim]{Kvamme}. Together with the description of the induced structure in Kvamme \cite[Remark~8.3]{Kvamme}, it identifies the sequences induced from $\B$ with the prescribed sequences on $\M$, using the canonical structure on $\widehat\M$.

For the last formulation, choose the complements inside a subcategory $\B$ satisfying the two conditions. Then $\B(M_-)\subseteq\B$. Conversely, $\B(M_-)$ itself satisfies the second condition, so \eqref{eq:descent} allows the preceding implication to be applied.
\end{proof}

\section{Additive reconstruction}\label{sec:relative}\label{sec:towers}

From now on, let $d\geq2$ and let $(\F,\Sigma,\Theta)$ be a weakly idempotent complete $(d+2)$-angulated category. We follow the rotation convention of Geiss, Keller and Oppermann \cite[Section~1.1]{GKO}. The functor $\Sigma$ is the higher suspension, and $\Theta$ is the class of $(d+2)$-angles
$$
F_0\longrightarrow F_1\longrightarrow\cdots\longrightarrow F_{d+1}\longrightarrow\Sigma F_0.
$$

Let $\T$ be a triangulated category with suspension $[1]$, and write $[i]$ for its $i$th power. A functorially finite subcategory $\mathcal U$ is $d$-cluster tilting if
$$
\begin{aligned}
\mathcal U&=\{X\in\T:\T(\mathcal U,X[i])=0\text{ for }1\leq i<d\}\\
          &=\{X\in\T:\T(X,\mathcal U[i])=0\text{ for }1\leq i<d\}.
\end{aligned}
$$
The vanishing of $\T(\mathcal U,\mathcal U[i])$ for $1\leq i<d$ is called $d$-rigidity. A $d$-cluster tilting subcategory satisfying $\mathcal U[d]=\mathcal U$ is called $d\mathbb Z$-cluster tilting, as in Jasso and Muro \cite[Section~1.3]{JM}.

A triangulated realization of $(\F,\Sigma,\Theta)$ consists of a triangulated category $\T$, a fully faithful additive functor $j:\F\to\T$ and a natural isomorphism $[d]\circ j\cong j\Sigma$ such that $j\F$ is $d$-cluster tilting and the induced $(d+2)$-angulation agrees with $\Theta$ under this identification. The ambient category may be any triangulated category.

The algebraicity hypothesis in Kvamme's realization theorem \cite[Theorem~7.5]{Kvamme} refers to the following construction of Jasso \cite[Definitions~5.5 and~5.12]{Jasso}. A $d$-exact category is Frobenius if it has enough projectives and enough injectives and these classes coincide. Its stable category is the quotient by the ideal of maps factoring through projective objects. A $(d+2)$-angulated category is algebraic if it is equivalent, as a $(d+2)$-angulated category, to such a stable category. For $d=1$ this gives the usual notion of an algebraic triangulated category.

For subcategories $\mathcal U,\mathcal V$ of $\T$, write $\mathcal U*\mathcal V$ for the full subcategory of objects $X$ occurring in a triangle $U\to X\to V\to U[1]$ with $U\in\mathcal U$ and $V\in\mathcal V$. In any realization, after identifying $\F$ with its image, we have
$$
\T=\F*\F[1]*\cdots*\F[d-1]
$$
by \cite[Theorem~1.3.7]{JM}. Thus, starting with $\F$, it suffices to reconstruct $\F*\M[1]$ from each partial product $\M=\F*\cdots*\F[r-1]$ with $1\leq r<d$. Rotating a triangle $B\to X\to A[1]\to B[1]$ exhibits $X$ as a cone of a map $A\to B$ with $A\in\M$ and $B\in\F$. This explains the choice of arrows in the following construction.

Let $\M$ be an additive category with a fully faithful additive functor $j:\F\to\M$. We omit $j$ in the formulas of this section. Let $\A(\M,\F)$ be the full subcategory of the arrow category of $\M$ whose objects are the morphisms $f:A\to B$ with $A\in\M$ and $B\in\F$. A morphism from $f:A\to B$ to $g:A'\to B'$ is a commutative square
$$
\xymatrix@C=36pt@R=20pt{
A\ar[r]^-f\ar[d]_-a&B\ar[d]^-b\\
A'\ar[r]_-g&B'.
}
$$
We denote this morphism by $(a,b)$.

For two such objects, put
\begin{equation}\label{eq:relative-N}
N(f,g)=
\left\{(a,b):ga=bf,\ a=uf,\ b=gv
\text{ for some }u,v:B\to A'\right\}.
\end{equation}
The two factorizations use independent morphisms $u$ and $v$. Let
$$
\mathcal{D}(\M,\F)=\A(\M,\F)/N.
$$
Write $\mathrm{Ab}$ for the category of abelian groups. A $\mathcal{D}$-bimodule means a biadditive functor $\mathcal{D}^{\rm op}\times \mathcal{D}\to\mathrm{Ab}$. The coefficient bimodule for the present construction will be the following quotient of abelian groups.
\begin{equation}\label{eq:relative-K}
K(f,g)=
\dfrac{\{a:A\to A':ga=0,\ a=uf
\text{ for some }u:B\to A'\}}
{\{uf:u:B\to A',\ gu=0\}}.
\end{equation}

\begin{lemma}\label{lem:bimodule}
The collection $N$ is an ideal, and $K$ is a biadditive $\mathcal{D}(\M,\F)$-bimodule. For morphisms represented by squares with first components $r$ and $r'$, its actions are
$$
[a]\longmapsto[ar],
\hspace{2mm}
[a]\longmapsto[r'a].
$$
\end{lemma}
\begin{proof}
We use the following diagram of composable squares to check the ideal property.
$$
\xymatrix@C=27pt@R=20pt{
A_0\ar[r]^-r\ar[d]_-{f_0}&A\ar[r]^-a\ar[d]_-f&A'\ar[r]^-{r'}\ar[d]_-g&A''\ar[d]^-h\\
B_0\ar[r]_-s&B\ar[r]_-b&B'\ar[r]_-{s'}&B''.
}
$$
Closure of $N$ under addition is immediate. If the middle square belongs to $N$, write $a=uf$ and $b=gv$. The equality $fr=sf_0$ shows that
$$
ar=ufr=usf_0,\hspace{2mm}bs=gvs.
$$
Thus precomposition preserves the two factorizations in \eqref{eq:relative-N}. For a square $(r',s'):g\to h$, the equality $hr'=s'g$ gives $r'a=(r'u)f$ and $s'b=s'gv=hr'v$. Thus postcomposition also preserves both factorizations, proving that $N$ is an ideal.

If $a=uf$ and $ga=0$, then $ar=usf_0$ and $gar=0$. If $a=uf$ and $gu=0$, then $ar=(us)f_0$ and $g(us)=0$, so the denominator in \eqref{eq:relative-K} is also preserved. For a square $(r',s'):g\to h$, one has $hr'a=s'ga=0$ and $r'a=(r'u)f$. Moreover, $gu=0$ implies $h(r'u)=s'gu=0$, so the denominator is preserved under postcomposition as well.

It remains to check that $N$ acts trivially. If $(r',s')\in N(g,h)$, write $r'=vg$. Then $r'a=vga=0$. If $(r,s)\in N(f_0,f)$, write $r=vf_0$ and $s=fw$. Since $fr=sf_0$, we obtain
$$
ar=ufr=ufwf_0.
$$
This belongs to the denominator of $K(f_0,g)$, because $gufw=gaw=0$. The actions therefore descend to $\mathcal{D}(\M,\F)$.
\end{proof}

A singular extension of an additive category $\mathcal{D}$ by a $\mathcal{D}$-bimodule $K$ is an additive category $\mathcal{E}$ with the same object labels as $\mathcal{D}$, an additive functor $\pi:\mathcal{E}\to \mathcal{D}$ which is the identity on objects and surjective on morphisms, and an identification $\Ker\pi=K$ such that $K^2=0$ and the induced actions agree with the prescribed bimodule structure. This is the convention of Pirashvili \cite[Section~2.6]{Pirashvili}. The extensions need not split as extensions of abelian groups.

\begin{lemma}\label{lem:reconstruction}
Suppose that $\M$ is a full additive subcategory of a triangulated category $(\T,[1])$, that $\F\subseteq\M$, and that
\begin{equation}\label{eq:relative-vanishing}
\T(\F,\M[1])=0=\T(\M[1],\F).
\end{equation}
For each $f:A\to B$ in $\A(\M,\F)$, choose a triangle
\begin{equation}\label{eq:chosen-triangle}
A\xrightarrow{f}B\xrightarrow{i_f}C_f\xrightarrow{q_f}A[1].
\end{equation}
There is a singular extension
\begin{equation}\label{eq:reconstruction-extension}
0\longrightarrow K\longrightarrow \mathcal{E}
\xrightarrow{\pi}\mathcal{D}(\M,\F)\longrightarrow0,
\end{equation}
where $K$ is given by \eqref{eq:relative-K}. Evaluation at $C_f$ is fully faithful from $\mathcal{E}$ to $\T$ and has essential image $\F*\M[1]$.
\end{lemma}
\begin{proof}
Let $\mathcal{G}$ have the same objects as the arrow category. A morphism from $f$ to $g$ is a commutative diagram
$$
\xymatrix@C=22pt@R=18pt{
A\ar[r]^-f\ar[d]_-a&B\ar[r]^-{i_f}\ar[d]_-b&C_f\ar[r]^-{q_f}\ar[d]_-h&A[1]\ar[d]^-{a[1]}\\
A'\ar[r]_-g&B'\ar[r]_-{i_g}&C_g\ar[r]_-{q_g}&A'[1].
}
$$
We write it as $(a,b,h)$. There are functors
$$
p:\mathcal{G}\longrightarrow\A(\M,\F),\hspace{2mm}
(a,b,h)\longmapsto(a,b),
$$
and
$$
e:\mathcal{G}\longrightarrow\T,\hspace{2mm}
(a,b,h)\longmapsto h.
$$
The functor $p$ is full by the triangle axiom for completing a commutative square.

The functor $e$ is also full. Given $h:C_f\to C_g$, the equality $\T(B,A'[1])=0$ implies that $hi_f$ factors through $i_g$. Choose $b:B\to B'$ with $i_gb=hi_f$. Complete the square between the rotations of the chosen triangles. Its third component is $a[1]$ for some $a:A\to A'$, and $(a,b,h)$ is the required lift.

The morphisms in $\Ker e$ are precisely the triples $(a,b,0)$ whose squares lie in $N$. Indeed, $i_gb=0$ gives $b=gv$, and $(a[1])q_f=0$ gives $a=uf$. Conversely, these factorizations, together with $ga=bf$, make $(a,b,0)$ a triangle morphism. Thus $p$ identifies $\Ker e$ with $N$.

We calculate $\Ker p$. Its elements are maps $h:C_f\to C_g$ satisfying
$$
hi_f=0,\hspace{2mm}q_gh=0.
$$
The first equality gives $h=rq_f$ for some $r:A[1]\to C_g$. By \eqref{eq:relative-vanishing}, the map
$$
\T(A[1],C_g)\xrightarrow{(q_g)_*}\T(A[1],A'[1])
$$
is injective and has image $\Ker(g[1])_*$. Hence $q_gr=a[1]$ for a unique $a:A\to A'$ with $ga=0$. The second equality, $(a[1])q_f=0$, says exactly that $a=uf$ for some $u:B\to A'$.

If $r$ is replaced without changing $rq_f$, its difference has the form $t(f[1])$ with $t:B[1]\to C_g$. Since $\T(B[1],B')=0$, composition with $q_g$ identifies such $t$ with the morphisms $u[1]:B[1]\to A'[1]$ satisfying $gu=0$. Thus the corresponding change of $a$ is exactly a denominator term in \eqref{eq:relative-K}. Conversely, every numerator element in that formula lifts to $r$ and hence to $h$. This identifies $\Ker p$ with $K$.

If $h=rq_f$ and $h'=r'q_g$ belong to consecutive kernel groups, then
$$
h'h=r'q_gh=0.
$$
Consequently $\Ker p$ is square zero. Put $\mathcal{E}=\mathcal{G}/\Ker e$ and define $\pi:\mathcal{E}\to \mathcal{D}(\M,\F)$ by sending the class of $(a,b,h)$ to the class of $(a,b)$. The equality $p(\Ker e)=N$ gives the commutative diagram
$$
\xymatrix@C=42pt@R=20pt{
\mathcal G\ar[r]^-p\ar[d]&\A(\M,\F)\ar[d]\\
\mathcal E\ar[r]_-\pi&\mathcal D(\M,\F),
}
$$
where the vertical maps are quotient functors. Thus $\pi$ is well defined. If its value is zero, subtract the triple $(a,b,0)\in\Ker e$ to obtain $(0,0,h)\in\Ker p$. Since $\Ker e\cap\Ker p=0$, this identifies $\Ker\pi$ with the bimodule $K$ just calculated and proves \eqref{eq:reconstruction-extension}. The induced actions on its kernel are the actions in Lemma~\ref{lem:bimodule}. Evaluation is fully faithful by construction. Finally, the triangles \eqref{eq:chosen-triangle}, and their rotations, identify its essential image with $\F*\M[1]$.
\end{proof}

The following elementary facts will be used for arbitrary singular extensions, whether or not an ambient triangulated category has yet been constructed.

\begin{lemma}\label{lem:canonical-maps}
Let $\mathcal{E}\to \mathcal{D}(\M,\F)$ be a singular extension by \eqref{eq:relative-K}. There are fully faithful additive functors
$$
j_{\mathcal{E}}:\F\longrightarrow \mathcal{E},\hspace{2mm}B\longmapsto(0\to B),
\hspace{2mm}
s_{\mathcal{E}}:\M\longrightarrow \mathcal{E},\hspace{2mm}A\longmapsto(A\to0).
$$
For each $f:A\to B$, there are uniquely determined morphisms
$$
i_f:j_{\mathcal{E}}B\longrightarrow f,\hspace{2mm}
q_f:f\longrightarrow s_{\mathcal{E}}A
$$
whose images are the squares $(0,1_B)$ and $(1_A,0)$. Moreover,
\begin{equation}\label{eq:hom-formulas}
\begin{aligned}
\mathcal{E}(f,j_{\mathcal{E}}C)&\cong\{b:B\to C:bf=0\},\\
\mathcal{E}(j_{\mathcal{E}}C,f)&\cong
\Coker\bigl(\M(C,A)\xrightarrow{f\circ-}\F(C,B)\bigr),
\end{aligned}
\end{equation}
and $\mathcal{E}(j_{\mathcal{E}}B,s_{\mathcal{E}}A)=0=\mathcal{E}(s_{\mathcal{E}}A,j_{\mathcal{E}}B)$.
\end{lemma}
\begin{proof}
In every indicated morphism group the bimodule $K$ is zero. For maps between labels with zero source, the quotient squares are exactly the morphisms in $\F$. Between labels with zero target they are exactly the morphisms in $\M$. This proves full faithfulness. The canonical maps $i_f$ and $q_f$ lift the upper and lower squares, respectively, in the diagram
$$
\xymatrix@C=38pt@R=18pt{
0\ar[r]\ar[d]&B\ar@{=}[d]\\
A\ar[r]^-f\ar@{=}[d]&B\ar[d]\\
A\ar[r]&0.
}
$$
Their lifts are unique because the corresponding kernel groups vanish.

A square from $f$ to $0\to C$ is determined by $b$ with $bf=0$, and no nonzero such square lies in $N$. A square from $0\to C$ to $f$ is determined by an arbitrary $b:C\to B$, and the squares in $N$ are exactly those with $b=fv$. These observations give \eqref{eq:hom-formulas}. The two remaining groups have only the zero square.
\end{proof}

Extensions may first be constructed as preadditive categories. The resulting category is additive because the quotient is additive and the coefficient functor is biadditive, as recalled by Pirashvili \cite[Section~2.8]{Pirashvili}. Thus no additional choice of direct sums is needed in the construction.

The preceding lemmas describe one extension step. We now iterate this construction and specify how consecutive steps agree. Start with $(\F,\Sigma,\Theta)$. Put $\mathcal{E}_1=\F$ and $j_1=\id_\F$. Having constructed $\mathcal{E}_{r-1}$ with $j_{r-1}:\F\to \mathcal{E}_{r-1}$, form
$$
\mathcal{D}_r=\mathcal{D}(\mathcal{E}_{r-1},j_{r-1}\F),\hspace{2mm}
K_r=K(\mathcal{E}_{r-1},j_{r-1}\F)
$$
by \eqref{eq:relative-N} and \eqref{eq:relative-K}, and choose a singular extension
\begin{equation}\label{eq:tower}
0\longrightarrow K_r\longrightarrow \mathcal{E}_r
\xrightarrow{\pi_r}\mathcal{D}_r\longrightarrow0.
\end{equation}
Lemma~\ref{lem:canonical-maps} gives functors $j_r:\F\to \mathcal{E}_r$ and $s_r:\mathcal{E}_{r-1}\to \mathcal{E}_r$.

Set $\iota_1=j_2$. For $r\geq3$, an object of $\mathcal{E}_{r-1}$ has an old arrow label $f:A\to j_{r-2}B$. Its new label is
\begin{equation}\label{eq:overlap-label}
\rho_r(f)=
\bigl(\iota_{r-2}A
\xrightarrow{\iota_{r-2}f}j_{r-1}B\bigr).
\end{equation}
We use the identification $\iota_{r-2}j_{r-2}=j_{r-1}$. Restriction of $\mathcal{D}_r$ and $K_r$ to these labels identifies them with $\mathcal{D}_{r-1}$ and $K_{r-1}$, since $\iota_{r-2}$ is fully faithful.

\begin{definition}\label{def:tower}
A compatible sequence of singular extensions consists of the extensions \eqref{eq:tower}, together with, for every $r\geq3$, an isomorphism between the restriction of \eqref{eq:tower} along \eqref{eq:overlap-label} and the preceding extension. Such an isomorphism induces a fully faithful functor $\iota_{r-1}:\mathcal{E}_{r-1}\to \mathcal{E}_r$. The identifications are taken over the specified quotient and bimodule.
\end{definition}

Equivalently, the chosen isomorphism gives a commutative diagram of extensions
$$
\xymatrix@C=15pt@R=18pt{
0\ar[r]&K_{r-1}\ar[r]\ar@{=}[d]&\mathcal E_{r-1}\ar[r]\ar[d]^-{\sim}&\mathcal D_{r-1}\ar[r]\ar@{=}[d]&0\\
0\ar[r]&K_{r-1}\ar[r]&\rho_r^*\mathcal E_r\ar[r]&\mathcal D_{r-1}\ar[r]&0.
}
$$
Here $\rho_r^*\mathcal E_r$ means the restriction of the extension to the labels in \eqref{eq:overlap-label}, using the stated identifications of the quotient and bimodule. Object labels and their copies may be chosen so that these are literal inclusions. Alternatively, all statements can be read using the displayed fully faithful functors and their specified identifications. The map \eqref{eq:overlap-label} initially concerns objects. It is the chosen extension isomorphism which defines its action on morphisms.

Pirashvili \cite[Sections~2.6--2.8]{Pirashvili} identifies extension classes with
$$
e_r\in HH^2(\mathcal{D}_r,K_r).
$$
Here $HH^2$ denotes second Shukla cohomology, as in Pirashvili \cite[Introduction and Section~2.8]{Pirashvili}. We use only its classification of singular extensions, so the argument can equivalently be stated using actual extensions and their isomorphisms. In this notation the overlap requirement is $\operatorname{res}(e_r)=e_{r-1}$, together with a chosen isomorphism of the corresponding extensions. The use of Shukla cohomology allows nonsplit extensions of abelian groups. Ordinary split extension data over a field would not enumerate all additive extensions.

Write
$$
\mathcal{E}=\mathcal{E}_d,\hspace{2mm}\mathcal{C}=\widetilde{\mathcal{E}}.
$$
The objects of $\widetilde{\mathcal{E}}$ are pairs $(X,e)$ with $e^2=e\in \mathcal{E}(X,X)$, and its morphisms $a:(X,e)\to(Y,f)$ satisfy $a=fae$. The inclusion sends $X$ to $(X,1_X)$. Let $J_r:\mathcal{E}_r\to \mathcal{C}$ denote the composite inclusion, and put $j=J_1$. All these categories and functors have been obtained additively.

\begin{lemma}\label{lem:retracts}
For every $r$, if an object of $\mathcal{E}_r$ is a retract of $j_rB$ with $B\in\F$, then it is isomorphic to an object of $j_r\F$.
\end{lemma}
\begin{proof}
We argue by induction on $r$. The case $r=1$ is immediate. Write an object of $\mathcal{E}_r$ as $f:A\to j_{r-1}B$. Suppose that there are maps
$$
f\xrightarrow{\alpha}j_rC\xrightarrow{\beta}f,
\hspace{2mm}\beta\alpha=1_f.
$$
By \eqref{eq:hom-formulas}, their quotient squares can be written $(0,b)$ and $(0,c)$, where $bf=0$. The equality of their composite with $1_f$ in $\mathcal{D}_r$ gives
$$
(1_A,1_B-cb)\in N(f,f).
$$
In particular, $uf=1_A$ for some $u:j_{r-1}B\to A$. The induction hypothesis identifies $A$ with an object of $j_{r-1}\F$. Full faithfulness then makes $f$ a section between objects of $\F$.

Weak idempotent completeness of $\F$ supplies its complement $B_0$ in $\F$. Hence $f$, as an arrow, is isomorphic to the direct sum of an identity arrow and $0\to B_0$. The identity arrow is zero in $\mathcal{D}_r$ and also in $\mathcal{E}_r$, since its identity lies in a square zero ideal. Pirashvili \cite[Lemma~2.5.2]{Pirashvili} shows that the quotient by a nilpotent ideal reflects isomorphisms. Applying this to $\mathcal{E}_r\to \mathcal{D}_r$ gives $f\cong j_rB_0$.
\end{proof}

The lemma concerns retracts which already exist in $\mathcal{E}_r$. It does not assert that $\F$ contains every additional summand created in $\mathcal{C}$.

We next specify data which connect the successive extensions to the higher suspension. Choose an additive autoequivalence $[1]:\mathcal{C}\to \mathcal{C}$ and natural isomorphisms
\begin{equation}\label{eq:shift-comparisons}
\tau_r:J_rs_r\xrightarrow{\sim}[1]\circ J_{r-1}
\ (2\leq r\leq d),\hspace{2mm}
\eta:[d]\circ j\xrightarrow{\sim}j\Sigma.
\end{equation}
For each label $f:A\to j_{r-1}B$, these determine the following sequence, which will be required to be a triangle
\begin{equation}\label{eq:presentation}
J_{r-1}A\xrightarrow{J_{r-1}f}jB
\xrightarrow{J_ri_f}J_rf
\xrightarrow{\tau_{r,A}J_rq_f}(J_{r-1}A)[1].
\end{equation}

For every morphism $f_0:C_0\to C_1$ in $\F$, choose once and for all an angle in $\Theta$ beginning with it,
\begin{equation}\label{eq:input-angle}
C_0\xrightarrow{f_0}C_1\xrightarrow{f_1}C_2
\longrightarrow\cdots\longrightarrow
C_d\xrightarrow{f_d}C_{d+1}
\xrightarrow{f_{d+1}}\Sigma C_0.
\end{equation}
Put $Z_0=C_0$ and $k_0=f_0$. For $1\leq a\leq d-1$, regard
$$
k_{a-1}:Z_{a-1}\longrightarrow C_a
$$
as an object label in $\mathcal{E}_{a+1}$ and call it $Z_a$. The canonical sequences have the form
\begin{equation}\label{eq:support-initial}
Z_{a-1}\xrightarrow{k_{a-1}}C_a
\xrightarrow{i_a}Z_a\xrightarrow{b_a}Z_{a-1}[1].
\end{equation}
Here and below the inclusions in $\mathcal{C}$ are suppressed.

\begin{lemma}\label{lem:support-maps}
There is a unique morphism $k_a:Z_a\to C_{a+1}$ making the following diagram commute.
$$
\xymatrix@C=24pt@R=18pt{
Z_{a-1}\ar[r]^-{k_{a-1}}\ar[d]&C_a\ar[r]^-{i_a}\ar[d]^-{f_a}&Z_a\ar[r]^-{b_a}\ar@{-->}[d]^-{k_a}&Z_{a-1}[1]\ar[d]\\
0\ar[r]&C_{a+1}\ar@{=}[r]&C_{a+1}\ar[r]&0.
}
$$
\end{lemma}
\begin{proof}
For $a=1$, exactness of the chosen angle gives $f_1f_0=0$, so existence and uniqueness follow from the first formula in \eqref{eq:hom-formulas}. Suppose $a>1$. We have
$$
(f_ak_{a-1})i_{a-1}=f_af_{a-1}=0.
$$
The same formula shows that precomposition with $i_{a-1}$ is injective on maps to $C_{a+1}$. Thus $f_ak_{a-1}=0$. Applying \eqref{eq:hom-formulas} at the next layer proves the assertion.
\end{proof}

Choose a morphism $\ell:C_{d+1}\to Z_{d-1}[1]$. We use this morphism in the last sequence
\begin{equation}\label{eq:support-last}
Z_{d-1}\xrightarrow{k_{d-1}}C_d
\xrightarrow{f_d}C_{d+1}\xrightarrow{\ell}Z_{d-1}[1].
\end{equation}
We also require the equality
\begin{equation}\label{eq:boundary}
\eta_{C_0}(b_1[d-1])(b_2[d-2])
\cdots(b_{d-1}[1])\ell=j(f_{d+1}).
\end{equation}
More explicitly, put $\gamma=b_1[d-1]b_2[d-2]\cdots b_{d-1}[1]$. Then \eqref{eq:boundary} is the commutativity of
$$
\xymatrix@C=26pt@R=20pt{
C_{d+1}\ar[r]^-\ell\ar[dr]_-{j(f_{d+1})}&Z_{d-1}[1]\ar[r]^-\gamma&C_0[d]\ar[d]^-{\eta_{C_0}}\\
&j\Sigma C_0\ar@{=}[r]&j\Sigma C_0.
}
$$
The inclusions are suppressed as above. This is the boundary convention of Geiss, Keller and Oppermann \cite[Theorem~1]{GKO}.

\section{Triangulated realizations and equivalences}\label{sec:realization}\label{sec:obstructions}

The construction in the preceding section gives an additive category and sequences which must become triangles in a realization. Here we determine when this is possible. We first recall the descriptions of pretriangulations and of the octahedral axiom that we use. We then prove that the resulting triangulation restricts to the category constructed in Section~\ref{sec:relative}.

For an idempotent complete additive category $\mathcal{C}$, an additive functor $M:\mathcal{C}^{\rm op}\to\mathrm{Ab}$ is finitely presented if it admits a presentation
$$
\mathcal{C}(-,C_1)\longrightarrow \mathcal{C}(-,C_0)\longrightarrow M\longrightarrow0.
$$
Following Chen et al.\ \cite[Section~3]{CILLSZ}, write $\modu \mathcal{C}$ for the category of these functors. Suppose that $\modu \mathcal{C}$ is abelian Frobenius, that is, it is abelian with enough projectives and enough injectives, and the two classes coincide. Its projective objects, which are also injective, are the representable functors $\mathcal{C}(-,U)$. The Yoneda embedding is $U\mapsto \mathcal{C}(-,U)$. The stable category of $\modu \mathcal{C}$ is obtained by identifying maps whose difference factors through a functor which is both projective and injective.

A complex $P$ in $\mathcal{C}$ is acyclic if the complex of abelian groups $\mathcal{C}(U,P)$ is exact for every $U\in \mathcal{C}$. Let $\Ac_{\mathrm{dg}}(\mathcal{C})$ be the differential graded category of these complexes, with the usual complexes of graded maps as morphism complexes. Following D\'iaz Cabrera and Muro \cite[Section~3]{DCM}, put
$$
\K=H^0\Ac_{\mathrm{dg}}(\mathcal{C})=\underline{\Ac}(\mathcal{C}).
$$
Thus morphisms in $\K$ are chain maps modulo chain homotopy. Its suspension is the complex shift $(P[1])^n=P^{n+1}$ with differential $d_{P[1]}^n=-d_P^{n+1}$. The chosen autoequivalence $[1]_{\mathcal C}$ of $\mathcal C$ also acts degreewise. Denote this second autoequivalence of $\K$ by $S$, so that $(SP)^n=P^n[1]_{\mathcal C}$ and $(Sd_P)^n=d_P^n[1]_{\mathcal C}$. The notation $S$ distinguishes this degreewise action from the shift of complexes. This triangulated structure on complexes is available before any triangulation of $\mathcal{C}$ has been chosen.

A pretriangulation satisfies the axioms for a triangulation with the possible exception of the octahedral axiom. Heller's correspondence \cite[Theorem~16.4]{Heller}, in the form of Chen et al.\ \cite[Theorem~3.3]{CILLSZ} and D\'iaz Cabrera and Muro \cite[Theorem~3.1]{DCM}, gives a bijection between pretriangulations on $(\mathcal{C},[1]_{\mathcal C})$ and natural isomorphisms
\begin{equation}\label{eq:heller}
\delta:S\xrightarrow{\sim}[3]\text{ on }\K,
\hspace{2mm}\delta_{X[1]}=-\delta_X[1].
\end{equation}
We call such a natural isomorphism a Heller parameter. A sequence $U\to V\to W\to U[1]_{\mathcal C}$ whose consecutive composites vanish extends to a periodic complex $P$ with $U,V,W$ in degrees $-1,0,1$. Its periodicity is given by $P^{n+3}=P^n[1]_{\mathcal C}$ and $d_P^{n+3}=d_P^n[1]_{\mathcal C}$. Equivalently, it is a $3$-$S$-periodic complex in the terminology of D\'iaz Cabrera and Muro \cite[Section~3]{DCM}. The sequence is distinguished exactly when $P$ is acyclic and
\begin{equation}\label{eq:heller-test}
\delta_P=[\epsilon_P],\hspace{2mm}
\epsilon_P^n=(-1)^n1_{P^n[1]_{\mathcal C}}:P^n[1]_{\mathcal C}\longrightarrow P^{n+3}.
\end{equation}
Periodic identifications are understood in this formula. Autoequivalences can be strictified when literal periodic equalities are desired.

We use the naturality defect product of D\'iaz Cabrera and Muro \cite[Definition~2.2]{DCM}. For $f:X\to Y$ and $g:Y\to Z$ in $\K$ with $gf=0$, it lies in the quotient
\begin{equation}\label{eq:defect-quotient}
Q(g,f)=
\dfrac{H^{-1}(SX,Z[3])}
{[3](g)H^{-1}(SX,Y[3])+H^{-1}(SY,Z[3])S(f)}.
\end{equation}
Here $H^{-1}(A,B)$ means degree $-1$ cohomology of the morphism complex $\Hom^\bullet(A,B)$ in $\Ac_{\mathrm{dg}}(\mathcal{C})$, whose differential on a degree $q$ map $h$ is $\partial h=d_Bh-(-1)^qhd_A$. Thus every term of \eqref{eq:defect-quotient} is determined by the additive category and $S$. The naturality equalities are represented by the commutative diagram in $\K$
$$
\xymatrix@C=32pt@R=18pt{
SX\ar[r]^-{S(f)}\ar[d]_-{\delta_X}&SY\ar[r]^-{S(g)}\ar[d]_-{\delta_Y}&SZ\ar[d]^-{\delta_Z}\\
X[3]\ar[r]_-{f[3]}&Y[3]\ar[r]_-{g[3]}&Z[3].
}
$$
At the level of complexes these squares commute up to homotopy. To compute the defect product, choose chain representatives $\alpha,\beta,\widetilde\delta$ and homotopies $s,x,y$ with
$$
\begin{aligned}
\partial s&=\beta\alpha,\\
\partial x&=\widetilde\delta_Y S\alpha-[3](\alpha)\widetilde\delta_X,\\
\partial y&=\widetilde\delta_Z S\beta-[3](\beta)\widetilde\delta_Y.
\end{aligned}
$$
The product is the class, modulo the denominator in \eqref{eq:defect-quotient}, of
$$
\widetilde\delta_ZS(s)-[3](s)\widetilde\delta_X
-yS(\alpha)-[3](\beta)x.
$$
The dg shift includes its usual signs on homogeneous morphisms. The theorem of D\'iaz Cabrera and Muro \cite[Theorem~4.11]{DCM} states that the pretriangulation satisfies the octahedral axiom if and only if
\begin{equation}\label{eq:octahedral-test}
\langle g,f\rangle_\delta=0
\text{ for all }f,g\text{ with }gf=0.
\end{equation}
This is a condition in a homotopy category constructed from the additive category $\mathcal{C}$. It does not require a dg enhancement of the sought ambient triangulated category.

\begin{definition}\label{def:parameters}
A parameter in $\Par(\F,\Sigma,\Theta)$ consists of a compatible sequence of singular extensions, the data \eqref{eq:shift-comparisons}, a connecting morphism $\ell$ in the last supporting sequence for each chosen angle, and a natural isomorphism \eqref{eq:heller}, satisfying the following conditions.
\begin{enumerate}
\item The category $\modu \mathcal{C}$ is abelian Frobenius.
\item The naturality defect products satisfy \eqref{eq:octahedral-test}.
\item The periodic complexes associated with \eqref{eq:presentation} and \eqref{eq:support-last} are acyclic and satisfy \eqref{eq:heller-test}.
\item Every chosen angle satisfies \eqref{eq:boundary}.
\end{enumerate}
\end{definition}

Every object, group and morphism in Definition~\ref{def:parameters} has been constructed from the given category. In particular, the definition does not quantify over an unknown triangulated category.

\begin{theorem}[Realization criterion]\label{thm:realization}
Every realization of $(\F,\Sigma,\Theta)$ yields a parameter in $\Par(\F,\Sigma,\Theta)$. Conversely, every such parameter makes the essential image of $\mathcal{E}_d$ in $\mathcal{C}$ into a triangulated category in which $j\F$ is $d\mathbb Z$-cluster tilting, and its induced $(d+2)$-angulation is precisely $\Theta$.
\end{theorem}
\begin{proof}
We first prove necessity. Identify $\F$ with its image in a realization $(\T,[1])$. Write
$$
\T_r=\F*\F[1]*\cdots*\F[r-1].
$$
The finite resolution property for a cluster tilting subcategory gives $\T_d=\T$. We use this property as in Geiss, Keller and Oppermann \cite[proof of Theorem~1]{GKO}, where the required approximation resolutions are used to construct the angles. The formulation in terms of extension products is also recorded by Jasso and Muro \cite[Theorem~1.3.7]{JM}.

For $r\leq d$, rigidity and $\F[d]=\F$ give
$$
\T(\F,\T_{r-1}[1])=0=\T(\T_{r-1}[1],\F).
$$
Lemma~\ref{lem:reconstruction} applies successively, with cone image $\T_r$. When a label has already appeared, use the same chosen cone and triangle. This gives the required overlap isomorphisms. Hence $\mathcal{E}_d$ is additively equivalent to $\T$.

Balmer and Schlichting \cite[Theorem~1.5]{BS} extend the triangulation to its idempotent completion. Transporting it to $\mathcal{C}$ gives the Frobenius condition and \eqref{eq:heller}. Its octahedral axiom gives \eqref{eq:octahedral-test}. The chosen triangles give \eqref{eq:presentation}, and the triangles for arrows with zero target give the natural isomorphisms $\tau_r$. The realization supplies $\eta$.

Each chosen angle \eqref{eq:input-angle} has a supporting diagram in $\T$. Replace its first $d-1$ cones by our chosen cones. The uniqueness in Lemma~\ref{lem:support-maps} identifies the intermediate maps with the maps already constructed. Transferring the last boundary yields \eqref{eq:support-last} and \eqref{eq:boundary}. This proves necessity.

For sufficiency, the cited Heller theorem and \eqref{eq:octahedral-test} give a triangulation on $\mathcal{C}$. Work with full essential images in $\mathcal{C}$, and write $\mathcal{F}_i=(j\F)[i]$. The sequences \eqref{eq:presentation} give, by induction,
\begin{equation}\label{eq:layer-images}
\mathcal{E}_r=\mathcal{F}_0*\mathcal{F}_1*\cdots*\mathcal{F}_{r-1}.
\end{equation}
For the reverse inclusion at each step, a triangle representing an object of $\mathcal{F}_0*\mathcal{E}_{r-1}[1]$ rotates to a triangle starting in a morphism $A\to B$ with $A\in \mathcal{E}_{r-1}$ and $B\in\F$. This is one of the object labels at the next layer, and uniqueness of its cone gives the inclusion.

Lemma~\ref{lem:canonical-maps} and the comparisons $\tau_r$ yield
\begin{equation}\label{eq:rigidity}
\mathcal{C}(\mathcal{F}_0,\mathcal{F}_i)=0=\mathcal{C}(\mathcal{F}_i,\mathcal{F}_0)\ (1\leq i<d),
\hspace{2mm}\mathcal{F}_{i+d}=\mathcal{F}_i.
\end{equation}
The second equality follows from $\eta$. Indeed, iterating the embeddings given by arrows with zero target identifies each $(jF)[i]$ with its corresponding object in the successive extensions, so the Hom vanishings are those already computed additively.

We next show that $\mathcal E_d$ is closed under suspension and extensions. We use the rearrangement of extension products in Jasso and Muro \cite[proof of Theorem~1.3.9]{JM}. The additional point here is to establish closure inside $\mathcal E_d$ itself and recover the cluster tilting equalities in the original weakly idempotent complete category $\F$, using Lemma~\ref{lem:retracts}.

The supporting triangles now control the periodic boundary. In \eqref{eq:support-last}, rotation gives
$$
Z_{d-1}\in \F[-1]*\F.
$$
Proceeding backwards through \eqref{eq:support-initial} gives
$$
Z_1\in \F[-(d-1)]*\F[-(d-2)]*
\cdots*\F[-1]*\F.
$$
Consequently $Z_1[-1]\in \mathcal{F}_0*\cdots*\mathcal{F}_{d-1}=\mathcal{E}_d$. Every object of $\F[-1]*\F$ is isomorphic to $C[-1]$, where $C$ is a cone of a morphism in $\F$, and we have chosen a supporting angle for every such morphism. It follows that
\begin{equation}\label{eq:boundary-closure}
\mathcal{F}_{d-1}*\mathcal{F}_0\subseteq \mathcal{E}_d.
\end{equation}

Put $\mathcal{E}=\mathcal{F}_0*\cdots*\mathcal{F}_{d-1}$. If $i\geq j$ and $(i,j)\neq(d-1,0)$, then $\mathcal{C}(\mathcal{F}_j,\mathcal{F}_i[1])=0$ by \eqref{eq:rigidity}. Thus an extension in $\mathcal{F}_i*\mathcal{F}_j$ splits and belongs to $\mathcal{F}_j*\mathcal{F}_i$. Also $\mathcal{F}_i*\mathcal{F}_i=\mathcal{F}_i$ for $d\geq2$. By associativity of extensions in $\mathcal{C}$ and \eqref{eq:boundary-closure},
$$
\mathcal{E}[1]=\mathcal{F}_1*\cdots*\mathcal{F}_{d-2}*(\mathcal{F}_{d-1}*\mathcal{F}_0)
\subseteq \mathcal{F}_1*\cdots*\mathcal{F}_{d-2}*\mathcal{E}\subseteq \mathcal{E}.
$$
The last inclusion is the rearrangement used by Jasso and Muro \cite[proof of Theorem~1.3.9, case $n=0$]{JM}. Here it interchanges only factors with indices at most $d-2$ past smaller indices and then combines equal adjacent factors. Thus it uses only the splitting inclusions just established and does not require closure under additional summands. For $d=2$ the first block is empty.

Since $\mathcal{E}[d]=\mathcal{E}$, repeated application of this inclusion gives
$$
\mathcal{E}=\mathcal{E}[d]\subseteq \mathcal{E}[d-1]\subseteq\cdots\subseteq \mathcal{E}[1]\subseteq \mathcal{E}.
$$
Hence $\mathcal{E}[1]=\mathcal{E}$. We then have
$$
\mathcal{E}*\mathcal{F}_0=\mathcal{F}_0*(\mathcal{F}_1*\cdots*\mathcal{F}_{d-1}*\mathcal{F}_0)
=\mathcal{F}_0*\mathcal{E}[1]=\mathcal{F}_0*\mathcal{E}=\mathcal{E}.
$$
Applying $[i]$ shows $\mathcal{E}*\mathcal{F}_i=\mathcal{E}$, and hence $\mathcal{E}*\mathcal{E}=\mathcal{E}$. Therefore $\mathcal{E}$ is a full triangulated subcategory of $\mathcal{C}$. In particular, the construction has not added the extra objects of $\widetilde{\mathcal{E}_d}$ to the ambient category.

We now prove that $j\F$ is $d$-cluster tilting in $\mathcal E$. The expression $\mathcal{E}=\mathcal{F}_0*(\mathcal{F}_1*\cdots*\mathcal{F}_{d-1})$ supplies a triangle
$$
F\longrightarrow X\longrightarrow V\longrightarrow F[1],
\hspace{2mm}F\in \mathcal{F}_0,\hspace{2mm} V\in \mathcal{F}_1*\cdots*\mathcal{F}_{d-1}.
$$
Write $a:F\to X$ for its first map. If $F'\in\mathcal F_0$ and $u:F'\to X$, then the composite $F'\to X\to V$ vanishes by \eqref{eq:rigidity}. The Hom exact sequence therefore gives the dotted morphism in
$$
\xymatrix@C=24pt@R=18pt{
F'\ar@{-->}[d]_-v\ar[dr]^-u&&\\
F\ar[r]_-a&X\ar[r]&V.
}
$$
Thus $a$ is a right $\mathcal F_0$-approximation. The expression $\mathcal{E}=\mathcal{E}[1]=(\mathcal{F}_1*\cdots*\mathcal{F}_{d-1})*\mathcal{F}_0$ supplies a left $\mathcal{F}_0$-approximation in the same way. Thus $\mathcal{F}_0$ is functorially finite.

Suppose that $\mathcal{E}(\mathcal{F}_0,X[i])=0$ for $1\leq i<d$. Periodicity rewrites this as $\mathcal{E}(\mathcal{F}_j,X)=0$ for $1\leq j<d$. In a triangle
$$
U\longrightarrow X\longrightarrow F'\longrightarrow U[1],
\hspace{2mm}U\in \mathcal{F}_1*\cdots*\mathcal{F}_{d-1},\hspace{2mm} F'\in \mathcal{F}_0,
$$
the first map is zero. Hence $X$ is a retract of $F'$, and Lemma~\ref{lem:retracts} implies $X\in \mathcal{F}_0$. Dually, $\mathcal{E}(X,\mathcal{F}_0[i])=0$ for the same range makes $X\to V$ zero in the preceding triangle and again implies $X\in \mathcal{F}_0$. Together with \eqref{eq:rigidity}, this is precisely the two cluster tilting orthogonality conditions.

Finally, let $\Theta'$ be the induced $(d+2)$-angulation on $\F$, transported through $\eta$. Every chosen angle \eqref{eq:input-angle} belongs to $\Theta'$ by its supporting triangles and \eqref{eq:boundary}. Let $C_\bullet$ be any angle of $\Theta$, and let $C'_\bullet$ be the chosen angle with the same first morphism. The morphism axiom gives a commutative diagram
$$
\xymatrix@C=15pt@R=18pt{
C_0\ar[r]^-{f_0}\ar@{=}[d]&C_1\ar[r]\ar@{=}[d]&C_2\ar[r]\ar[d]&\cdots\ar[r]&C_{d+1}\ar[r]\ar[d]&\Sigma C_0\ar@{=}[d]\\
C_0\ar[r]_-{f_0}&C_1\ar[r]&C'_2\ar[r]&\cdots\ar[r]&C'_{d+1}\ar[r]&\Sigma C_0.
}
$$
The resulting morphism of angles has identities in its first two positions. It is a weak isomorphism, meaning that two consecutive components are isomorphisms. Both sequences become exact after applying $\F(U,-)$ for every $U\in\F$. The weak isomorphism criterion of Geiss, Keller and Oppermann \cite[Lemma~1.4]{GKO} shows that this angle also belongs to $\Theta'$. Thus $\Theta\subseteq\Theta'$, and Geiss, Keller and Oppermann \cite[Proposition~1.5(c)]{GKO} give equality.
\end{proof}

\begin{remark}
The only use of weak idempotent completeness in the additive reconstruction is the complement in Lemma~\ref{lem:retracts}. In the realization proof this is exactly what turns the two orthogonality conditions into membership in the original $\F$. The higher angles have a different role. They imply \eqref{eq:boundary-closure}, which controls suspension across the last layer.
\end{remark}

He and Le \cite[Theorem~4.5]{HeLe} compare pretriangulations on a fixed additive category by studying exact lifts of the relative Heller comparison. In our setting the successive singular extensions can also change the underlying additive category. We therefore compare the Heller parameters along an additive equivalence between the two reconstructed categories.

\begin{theorem}\label{thm:unmarked}
Let $p,p'\in\Par(\F,\Sigma,\Theta)$ have final categories $\mathcal{E},\mathcal{E}'$, completions $\mathcal{C},\mathcal{C}'$ and Heller parameters $\delta,\delta'$. Write $S,S'$ for the degreewise suspension functors on acyclic complexes. Their ambient triangulated categories are triangle equivalent if and only if there exist an additive equivalence $H:\mathcal{E}\to \mathcal{E}'$ and a natural isomorphism
$$
\omega:\widetilde H\circ[1]_{\mathcal C}\xrightarrow{\sim}[1]_{\mathcal C'}\circ\widetilde H
$$
on the idempotent completions, such that the following diagram commutes.
\begin{equation}\label{eq:equivalence}
\begin{array}{l}
\xymatrix@C=36pt@R=22pt{
\widetilde H(SX)\ar[r]^-{\widetilde H(\delta_X)}\ar[d]_-{\omega_X}&(\widetilde HX)[3]\ar@{=}[d]\\
S'(\widetilde HX)\ar[r]_-{\delta'_{\widetilde HX}}&(\widetilde HX)[3]
}
\hspace{2mm}(X\in\underline{\Ac}(\mathcal C)).
\end{array}
\end{equation}
The functors and $\omega$ act degreewise on complexes. No preservation of $\F$, the successive extensions, or its chosen supporting data is required.
\end{theorem}
\begin{proof}
The additive extension $\widetilde H:\mathcal{C}\to \mathcal{C}'$ is an equivalence. It preserves acyclic complexes and commutes with their shifts. If \eqref{eq:equivalence} holds, the characterization \eqref{eq:heller-test}, with the periodic identifications transported through $\omega$, shows that $(\widetilde H,\omega)$ preserves distinguished triangles. Its restriction gives a triangle equivalence $\mathcal{E}\to \mathcal{E}'$.

Conversely, a triangle equivalence $\mathcal{E}\to \mathcal{E}'$ extends to their idempotent completions by Balmer and Schlichting \cite[Theorem~1.5]{BS}. Transporting the Heller parameter through this equivalence gives the Heller parameter of the transported pretriangulation. Uniqueness in Heller's correspondence therefore gives \eqref{eq:equivalence}.
\end{proof}

For two equivalent $(d+2)$-angulated categories, we may transport the angles along the equivalence and apply Theorem~\ref{thm:unmarked} to the same $\F$. By Theorem~\ref{thm:realization}, every realization gives a parameter for any choice of an angle beginning with each morphism. The resulting classification of ambient categories is therefore independent of these choices.

The realization theorem is an existence criterion, but it still quantifies over natural isomorphisms. We now separate the additive equations from the requirement of invertibility. This also describes the remaining choices when the additive data are fixed.

Fix a compatible sequence of singular extensions, the autoequivalence $[1]_{\mathcal C}$, the comparisons $\tau_r,\eta$, and the last connecting maps $\ell$. Denote this collection by $b$. At this stage require $\modu \mathcal{C}$ to be abelian Frobenius, \eqref{eq:boundary} to hold, and the sequences \eqref{eq:presentation} and \eqref{eq:support-last} to define acyclic periodic complexes. These requirements are imposed before choosing $\delta$. Let $\B_b$ be the resulting indexed family of periodic complexes with their prescribed maps $\epsilon_P$. The indexing is retained if the same complex occurs with different prescribed maps.

Write $\K_b=\underline{\Ac}(\mathcal{C})$ and set
$$
V_b=\{\delta:S\Rightarrow[3]\text{ on }\K_b:
\delta_{X[1]}=-\delta_X[1]\}.
$$
This is an abelian group. Explicitly, it is the subgroup of $\prod_X\K_b(SX,X[3])$ cut out by the naturality and shift equations. The shift equation identifies these transformations with graded natural transformations of degree zero between the cohomology functors of the two dg functors, as in D\'iaz Cabrera and Muro \cite[Section~4]{DCM}. Let $V_b^{\iso}$ be its subset of natural isomorphisms.

For each pair $f:X\to Y$, $g:Y\to Z$ in $\K_b$ with $gf=0$, use the group $Q_b(g,f)$ of \eqref{eq:defect-quotient}. Its denominator is independent of $\delta$. Naturality defect products are additive in $\delta$ by D\'iaz Cabrera and Muro \cite[Proposition~2.7(2)]{DCM}. Thus the following map is an abelian group homomorphism.
\begin{equation}\label{eq:obstruction-map}
\begin{aligned}
W_b&=
\prod_{gf=0}Q_b(g,f)\ \times\
\prod_{P\in\B_b}\K_b(SP,P[3]),\\
\Phi_b:V_b&\longrightarrow W_b,\\
\Phi_b(\delta)&=
\bigl((\langle g,f\rangle_\delta)_{gf=0},
(\delta_P)_{P\in\B_b}\bigr).
\end{aligned}
\end{equation}
Define
\begin{equation}\label{eq:obstruction-class}
\beta_b=(0,([\epsilon_P])_{P\in\B_b}),
\hspace{2mm}
o_b=[\beta_b]\in\Coker\Phi_b.
\end{equation}
All products use the size convention fixed in Section~\ref{sec:descent}.

\begin{theorem}\label{thm:linear}
For fixed $b$, the compatible Heller parameters are exactly
\begin{equation}\label{eq:solution-set}
\Sol_b=
\begin{cases}
\varnothing,&o_b\neq0,\\[1mm]
(\delta_b+\Ker\Phi_b)\cap V_b^{\iso},&o_b=0,
\end{cases}
\end{equation}
where $\delta_b$ is any solution of $\Phi_b(\delta_b)=\beta_b$ in the second case. Consequently, a realization exists if and only if at least one choice of additive data $b$ has $o_b=0$ and its solution coset contains a natural isomorphism.
\end{theorem}
\begin{proof}
The class \eqref{eq:obstruction-class} vanishes exactly when the additive equation is solvable. The difference of two solutions belongs to $\Ker\Phi_b$, and adding a kernel element to a solution gives another solution. This proves the asserted description of the additive solution set.

The first component of \eqref{eq:obstruction-map} imposes \eqref{eq:octahedral-test}, while the second imposes \eqref{eq:heller-test} on the prescribed sequences. The remaining conditions have already been imposed on $b$. A solution therefore belongs to $\Par$ exactly when it is invertible, and Theorem~\ref{thm:realization} applies. This also proves independence of the choice of $\delta_b$.
\end{proof}

\begin{remark}
The condition $o_b=0$ alone is insufficient. The group $V_b$ consists of natural transformations, not only natural isomorphisms, and it is not itself a ring whose units could be taken. The intersection in \eqref{eq:solution-set} keeps this distinction explicit.
\end{remark}

Suppose first that a Heller parameter $\delta_*:S\to[3]$ is known, without requiring compatibility with the prescribed sequences or the octahedral condition. We use the triangle center and its action on Heller parameters as in Chen et al.\ \cite[Section~2 and Lemma~3.7]{CILLSZ}. Write
$$
Z_\triangle(\K_b)
=\{z:\id_{\K_b}\Rightarrow\id_{\K_b}:z_{X[1]}=z_X[1]\}.
$$
This is the degree zero part of the graded center. Its elements are natural endomorphisms of the identity which commute with the complex shift. It is a commutative ring under addition and composition. A superscript $\times$ denotes the group of units of a ring. The map
$$
Z_\triangle(\K_b)\longrightarrow V_b,\hspace{2mm}
z\longmapsto\delta_*\circ S(z)
$$
is an isomorphism of additive groups and identifies $Z_\triangle(\K_b)^\times$ with $V_b^{\iso}$. Put $\Psi_b(z)=\Phi_b(\delta_*\circ S(z))$. When the additive equation has a solution $z_b$, formula \eqref{eq:solution-set} becomes
$$
\Sol_b\cong
(z_b+\Ker\Psi_b)\cap Z_\triangle(\K_b)^\times.
$$
If no Heller parameter exists, one uses \eqref{eq:solution-set} directly and its invertible subset is empty.

A stronger multiplicative description is available once a fully compatible parameter $\delta_0$ exists. Apply the naturality defect product to the two identity dg functors of $\Ac_{\mathrm{dg}}(\mathcal{C})$ and set
$$
\begin{aligned}
R_b&=\{z\in Z_\triangle(\K_b):
\langle g,f\rangle_z=0\text{ for every }gf=0\},\\
J_b&=\{z\in R_b:z_P=0\text{ for every }P\in\B_b\}.
\end{aligned}
$$

The additivity, composition and inverse formulas of D\'iaz Cabrera and Muro \cite[Corollary~2.6, Proposition~2.7(2), (5), and Corollary~2.8]{DCM} imply that $R_b$ is a unital subring of $Z_\triangle(\K_b)$ and that
$$
R_b^\times=R_b\cap Z_\triangle(\K_b)^\times.
$$
Moreover, $J_b$ is an ideal of $R_b$, since it is the intersection of the kernels of the evaluation homomorphisms $z\mapsto z_P$. We use these properties below.

\begin{theorem}\label{thm:torsor}
Assume that $\Sol_b$ contains $\delta_0$. Then $\Sol_b$ has a free and transitive action by the group
\begin{equation}\label{eq:relative-units}
\Gamma_b=(1+J_b)\cap R_b^\times.
\end{equation}
A choice of $\delta_0$ gives the bijection
\begin{equation}\label{eq:torsor-map}
u\longmapsto\delta_0\circ S(u).
\end{equation}
\end{theorem}
\begin{proof}
By the central action of Chen et al.\ \cite[Lemma~3.7 and the following paragraph]{CILLSZ}, every Heller parameter has a unique expression $\delta_0\circ S(u)$ with $u\in Z_\triangle(\K_b)^\times$. Since all defect products for $\delta_0$ vanish, the composition formulas of D\'iaz Cabrera and Muro \cite[Propositions~2.7(5) and~2.10]{DCM} give
$$
\langle g,f\rangle_{\delta_0\circ S(u)}=0
\hspace{2mm}\Longleftrightarrow\hspace{2mm}
\langle g,f\rangle_u=0.
$$
Thus the new parameter satisfies the octahedral condition exactly when $u\in R_b^\times$. It remains to impose the prescribed triangles.

For every prescribed $P$, one already has $\delta_{0,P}=[\epsilon_P]$. Therefore
$$
(\delta_0\circ S(u))_P=[\epsilon_P]
\hspace{2mm}\Longleftrightarrow\hspace{2mm}
S(u_P)=1_{SP}
\hspace{2mm}\Longleftrightarrow\hspace{2mm}
u_P=1_P.
$$
This is equivalent to $u-1\in J_b$. Hence \eqref{eq:torsor-map} is a bijection. The subgroup in \eqref{eq:relative-units} acts by composition with $S(u)$, and the bijection identifies this action with its regular action on itself.
\end{proof}

\begin{corollary}\label{cor:nilpotent}
If $J_b$ is nilpotent, then $\Gamma_b=1+J_b$. If $J_b^2=0$, the map $x\mapsto1+x$ identifies $(J_b,+)$ with $\Gamma_b$. If $J_b=0$, there is at most one compatible triangulation for the fixed data $b$.
\end{corollary}
\begin{proof}
For nilpotent $x$, the finite geometric series gives the inverse of $1+x$. When $J_b^2=0$, the product is $(1+x)(1+y)=1+x+y$. The final assertion follows from Theorem~\ref{thm:torsor} whenever a solution exists.
\end{proof}

By Theorems~\ref{thm:unmarked} and~\ref{thm:linear}, the triangle equivalence classes of ambient realizations are parametrized by
\begin{equation}\label{eq:global-classification}
\left(\coprod_b\Sol_b\right)\big/{\sim},
\end{equation}
where $b$ ranges over the choices of additive data satisfying the preliminary conditions, and $\sim$ is exactly \eqref{eq:equivalence}. In particular, uniqueness of an existing ambient category means that the quotient in \eqref{eq:global-classification} has one element. A nontrivial $\Gamma_b$ alone does not disprove uniqueness, since different compatible parameters can be identified by an additive equivalence and a suspension comparison, even with the same additive data. Equivalences between different choices of additive data must also be allowed.

Theorems~\ref{thm:realization} and~\ref{thm:linear} give Theorem~\ref{thm:intro}, and Theorem~\ref{thm:unmarked} gives Theorem~\ref{thm:intro-comparison}. The parametrization \eqref{eq:global-classification} may involve infinitely many choices and equations.

\section{Positive realizations and local invariants}\label{sec:examples}

We first evaluate the classification up to triangle equivalence in a case where all the intermediate layers can be computed directly. In this section the split triangulation means the class of finite direct sums of rotations of the trivial triangles $U\xrightarrow{1}U\to0\to U[1]$, together with their isomorphic copies. Split $(d+2)$-angulations on semisimple categories are described by Lin \cite[Theorem~5.3]{Lin}. For the category of vector spaces of finite dimension with identity higher suspension, the product realization below is given by Jasso and Muro \cite[Proposition~5.5.1 and Remark~5.5.2]{JM}. We include the argument that every ambient realization of an arbitrary semisimple category is equivalent to the stated product.

\begin{theorem}\label{thm:semisimple}
Suppose that the underlying additive category $\F$ is semisimple abelian. Then $(\F,\Sigma,\Theta)$ has a unique triangulated realization up to triangle equivalence. A realization is the semisimple additive category
$$
\T_{\mathrm{sp}}=\F^{\times d}
$$
with its split triangles and suspension
\begin{equation}\label{eq:semisimple-shift}
(X_0,X_1,\ldots,X_{d-1})[1]
=(\Sigma X_{d-1},X_0,\ldots,X_{d-2}).
\end{equation}
The embedding sends $X$ to $(X,0,\ldots,0)$.
\end{theorem}
\begin{proof}
The category $\T_{\mathrm{sp}}$ is semisimple abelian. Lin \cite[Theorem~5.3, with $n=3$]{Lin} gives its split triangulation for the autoequivalence \eqref{eq:semisimple-shift}.

Its subcategory supported in coordinate zero is functorially finite, by the coordinate inclusion and projection. If an object has a nonzero coordinate $X_r$ for $1\leq r<d$, then $X[d-r]$ has coordinate zero equal to $\Sigma X_r$. Taking this object in $\F$ detects a nonzero morphism to that shift. Hence the first cluster tilting orthogonality condition forces all the other coordinates to vanish. For the second condition, a nonzero coordinate $X_r$ is detected by a map to $(jX_r)[r]$. The converse vanishings are immediate from the disjoint coordinates. Therefore $j\F$ is $d$-cluster tilting, and $[d]\circ j=j\Sigma$.

Lin \cite[Theorem~5.3]{Lin}, together with the inclusion criterion of Geiss, Keller and Oppermann \cite[Proposition~1.5(c)]{GKO}, gives uniqueness of the split $(d+2)$-angulation on the fixed semisimple pair $(\F,\Sigma)$. Hence the induced structure is the given $\Theta$. This proves existence.

Now consider any realization $(\T,[1])$. The necessity proof of Theorem~\ref{thm:realization} gives $\T=\F*\F[1]*\cdots*\F[d-1]$. We prove by induction that
$$
\F*\F[1]*\cdots*\F[r-1]
=
\left\{\bigoplus_{i=0}^{r-1}F_i[i]:F_i\in\F\right\}.
$$
At the induction step every object is a cone of $f:A\to B$ with $A$ in the preceding layer and $B\in\F$. By periodic rigidity, $f$ is zero on the summands of $A$ with a positive power of $[1]$. Its component $f_0:A_0\to B$ in $\F$ is described by the commutative square
$$
\xymatrix@C=52pt@R=23pt{
A_0\ar[r]^-{f_0}\ar[d]_-{\sim}&B\ar[d]^-{\sim}\\
K\oplus I\ar[r]_-{\left(\begin{array}{cc}0&1_I\\0&0\end{array}\right)}&I\oplus Q.
}
$$
The cone of the lower map, and hence of $f_0$, is $Q\oplus K[1]$. The zero components contribute the corresponding shifts of the remaining summands. This proves the induction.

Rigidity also gives $\T(F[i],G[j])=0$ for $0\leq i\neq j<d$. Thus
$$
H:\F^{\times d}\longrightarrow\T,\hspace{2mm}
(F_0,\ldots,F_{d-1})\longmapsto\bigoplus_{i=0}^{d-1}(jF_i)[i]
$$
is fully faithful and essentially surjective. The specified isomorphism $[d]\circ j\cong j\Sigma$ supplies a natural suspension comparison for $H$. The source and target are semisimple. The uniqueness of their split triangulations follows from Lin \cite[Theorem~5.3, with $n=3$]{Lin} and Geiss, Keller and Oppermann \cite[Proposition~1.5(c)]{GKO}. The equivalence $H$, with its suspension comparison, therefore preserves the specified triangles.
\end{proof}

One can also see the collapse of the additive extension data directly. If $f:A\to B$ admits $t:B\to A$ with $ftf=f$, and $a=uf$ satisfies $ga=0$, then
$$
a=(at)f,\hspace{2mm}g(at)=0.
$$
Thus every numerator element in \eqref{eq:relative-K} already belongs to its denominator. In the semisimple case every relevant morphism has such a $t$, so $K_r=0$ at each step. Splitting the arrow into an identity part and a zero part identifies $\mathcal{E}_r$ with $\F^{\times r}$ by induction. The corresponding acyclic homotopy category is zero, and the relative unit group is trivial.

For a general $\F$, different choices of a singular extension can change the endomorphism ring of a cone. We compute the two possibilities in an example. Both occur in the realizations constructed in Subsection~\ref{sec:question3}.

For a ring $\Lambda$, write $\modu\Lambda$ and $\proj\Lambda$ for the categories of finitely generated left modules and finitely generated projective left modules, respectively. We specify right modules explicitly. For a class of objects $\mathcal X$, let $\add\mathcal X$ denote its closure under finite direct sums and direct summands.

\begin{proposition}\label{prop:dual-numbers}
Let $R=\mathbb F_2[t]/(t^2)$, let $\F=\proj R$, and consider the arrow $f:R\xrightarrow{t}R$. At the first extension step,
$$
\mathcal{D}_2(f,f)\cong\mathbb F_2,\hspace{2mm}K_2(f,f)\cong\mathbb F_2.
$$
Consequently, in any compatible sequence of singular extensions the endomorphism ring of the label $f$ is isomorphic either to $\mathbb F_2[\varepsilon]/(\varepsilon^2)$ or to $\mathbb Z/4\mathbb Z$.
\end{proposition}
\begin{proof}
A square $(a,b)$ satisfies $ta=bt$, which says that $a$ and $b$ have the same constant term. The ideal $N(f,f)$ consists of the pairs with $a,b\in(t)$. The quotient ring is therefore $\mathbb F_2$.

The numerator of \eqref{eq:relative-K} is $(t)$, while its denominator is zero. Indeed, if $tu=0$, then $u\in(t)$ and $ut=0$. The bimodule is consequently $\mathbb F_2$ with its usual left and right actions. Thus the endomorphism ring $A$ of $f$ fits into
$$
0\longrightarrow\mathbb F_2\longrightarrow A
\longrightarrow\mathbb F_2\longrightarrow0
$$
with square zero kernel. It has four elements. If $2\cdot1_A=0$, a nonzero element $\varepsilon$ of its kernel satisfies $\varepsilon^2=0$, and $\{1_A,\varepsilon\}$ identifies $A$ with the dual numbers. Otherwise $1_A$ has additive order four and generates $A$, so $A\cong\mathbb Z/4\mathbb Z$.
\end{proof}

\begin{remark}
The local calculation alone does not make either alternative a realization, since the remaining morphism groups, compositions, overlaps, suspension and angle tests must still be satisfied. Both alternatives will be realized in Corollary~\ref{cor:algebraic-input}. Forgetting multiplication in the local extension gives a class in $\Ext^1_{\mathbb Z}(\mathbb F_2,\mathbb F_2)\cong\mathbb F_2$. This class is zero for the dual numbers and nonzero for $\mathbb Z/4$. This is information that the original $5$-angulated category does not determine. Restricting the parameter construction to extensions linear over $\mathbb F_2$ would discard the second realization.
\end{remark}

A related invariant can be read from the original category without computing the extension groups.

\begin{proposition}\label{prop:annihilator}
Suppose that an integer $m$ satisfies $m1_F=0$ for every $F\in\F$. In every realization $(\T,[1])$ one has
$$
m^d1_X=0\hspace{2mm}\text{for every }X\in\T.
$$
\end{proposition}
\begin{proof}
If $U\xrightarrow{i}X\xrightarrow{p}V\to U[1]$ is a triangle and $a1_U=0$, then $(a1_X)i=0$. Exactness gives the dotted factorization in the commutative diagram
$$
\xymatrix@C=32pt@R=22pt{
U\ar[r]^-i\ar[dr]_-0&X\ar[r]^-p\ar[d]^-{a1_X}&V\ar@{-->}[dl]^-h\\
&X&
}
$$
so that $a1_X=hp$. If also $b1_V=0$, then
$$
ab1_X=b\,hp=h(b1_V)p=0.
$$
Every shifted object $F[i]$ is annihilated by $m$. Apply this observation successively to the $d$ layers in \eqref{eq:layer-images}, using $\T=\T_d$.
\end{proof}

For example, when $\F$ is annihilated by $2$, the bound in Proposition~\ref{prop:annihilator} permits morphism groups of exponent four. It does not force the ambient category to be linear over $\mathbb F_2$. At the same time, the property that every object is annihilated by a specified integer is preserved by every additive equivalence. It is therefore available for comparing the triangle equivalence classes in \eqref{eq:global-classification}.

\section{Applications to three questions of Kvamme}\label{sec:applications}

We apply the criteria to Questions~1--3 of Kvamme \cite[Introduction]{Kvamme}. The first example exhibits the obstruction to descent in Theorem~\ref{thm:intro-exact}. In the second, the higher suspension rules out a triangulated realization. In the third, the endomorphism rings of cones distinguish two ambient categories.

\subsection{Failure of descent in Question 1}\label{sec:question1}

Question~1 of Kvamme asks whether the weak idempotent completeness hypothesis can be omitted from the exact realization theorem. We apply Theorem~\ref{thm:descent} to an input for which every choice of complements fails. Fix $d\geq2$ and a field $k$. Let $Q$ be the oriented cycle with $d$ vertices and put $\Lambda=kQ/J^2$, where $J$ is the arrow ideal. Number its simple and indecomposable projective modules so that
\begin{equation}\label{eq:cyclic-projectives}
0\longrightarrow S_{i+1}\longrightarrow P_i\longrightarrow S_i\longrightarrow0
\end{equation}
for $i\in\mathbb Z/d\mathbb Z$. Let $\A$ be the abelian category of $\Lambda$-modules of at most countable dimension over $k$. A skeleton makes it essentially small.

\begin{lemma}\label{lem:countable-category}
Every object of $\A$ is isomorphic to
$$
P\oplus\bigoplus_{i=0}^{d-1}S_i^{(\kappa_i)},
\hspace{2mm}\kappa_i\in\mathbb N_0\cup\{\aleph_0\},
$$
where $P$ is a countably generated module which is both projective and injective. The full subcategory
$$
\mathcal C=\{P\oplus S_0^{(\kappa)}:
\kappa\in\mathbb N_0\cup\{\aleph_0\},\ P\text{ projective}\}
$$
is $d$-cluster tilting in $\A$.
\end{lemma}
\begin{proof}
Represent a module by vector spaces $V_i$ and maps $a_i:V_i\to V_{i+1}$ with $a_{i+1}a_i=0$. Put $B_i=\operatorname{Im}a_{i-1}$, and choose decompositions
$$
\Ker a_i=B_i\oplus H_i,
\hspace{2mm}V_i=B_i\oplus H_i\oplus C_i.
$$
The restriction of $a_i$ identifies $C_i$ with $B_{i+1}$. The spaces $H_i$ give the simple summands and these isomorphisms give the projective summands. This proves the decomposition, also in countable dimension.

For any allowed cardinal $\kappa$, the functors
$$
\Hom_\Lambda(P_i^{(\kappa)},V)=\Hom_k(k^{(\kappa)},V_i),
\hspace{2mm}
\Hom_\Lambda(V,P_i^{(\kappa)})=\Hom_k(V_{i+1},k^{(\kappa)})
$$
are exact. The projectives in the displayed decomposition are therefore injective as well. The sequences \eqref{eq:cyclic-projectives} give projective resolutions, and direct calculation yields, for $r\geq1$,
\begin{equation}\label{eq:cyclic-ext}
\Ext^r_\A(S_i^{(\kappa)},S_j^{(\lambda)})\cong
\begin{cases}
\Hom_k(k^{(\kappa)},k^{(\lambda)}),&j=i+r\pmod d,\\
0,&j\ne i+r\pmod d.
\end{cases}
\end{equation}
Formula~\eqref{eq:cyclic-ext} implies that $\mathcal C$ is $d$-rigid. If an object contains a summand isomorphic to $S_j$ with $j\ne0$, its extensions with $S_0$ in degrees $j$ and $d-j$ show that it belongs to neither of the corresponding orthogonality classes. Thus both classes equal $\mathcal C$.

For $j\ne0$, the maps $P_j^{(\kappa)}\twoheadrightarrow S_j^{(\kappa)}$ and $S_j^{(\kappa)}\rightarrowtail P_{j-1}^{(\kappa)}$ are respectively right and left $\mathcal C$-approximations. Indeed, maps involving $S_0$ vanish, while maps involving projectives lift and maps involving injectives extend. Use the identity on the remaining summands. These constructions give admissible approximations for every object, proving the assertion.
\end{proof}

\begin{theorem}\label{thm:q1-counterexample}
Let $\M_d$ be the full subcategory of $\mathcal C$ consisting of zero and the objects $P\oplus S_0^{(\kappa)}$ with $\kappa\ne0$. With the induced $d$-exact structure, $\M_d$ is a counterexample to Question~1.
\end{theorem}
\begin{proof}
The category $\mathcal C$ has its induced $d$-exact structure. Given an admissible $d$-exact sequence with end terms in $\M_d$, add the contractible complex $S_0\xrightarrow{1}S_0$ in each adjacent pair of middle degrees. Since there are $d\geq2$ middle terms, every middle term acquires a summand isomorphic to $S_0$. The end terms and the extension class remain unchanged. Thus $\M_d$ is $d$-extension closed, meaning that every admissible $d$-extension with end terms in $\M_d$ has an equivalent representative whose middle terms also lie in $\M_d$. Klapproth \cite[Theorem~E]{Klapproth} gives its inherited $d$-exact structure. The smallness hypothesis holds since $\mathcal C$ is essentially small.

The split epimorphism $S_0\oplus P_0\to S_0$ has no kernel in $\M_d$, since such a kernel would be its complement $P_0$ in $\A$, which is excluded. Hence $\M_d$ is not weakly idempotent complete. Since $C\oplus S_0$ and $S_0$ belong to $\M_d$ for every $C\in\mathcal C$, its weak idempotent completion is $\mathcal C$. This also identifies the $d$-exact structures. Indeed, adding identity complexes on $S_0$ in adjacent degrees, including the end degrees if necessary, stabilizes any admissible sequence in $\mathcal C$ to one with all terms in $\M_d$. The compatible uniqueness theorem of Kvamme \cite[Corollary~6.9]{Kvamme} therefore identifies the exact category $\E(\widehat{\M_d})$ with $\A$.

Set
$$
Z=\bigoplus_{i=0}^{d-1}S_i^{(\aleph_0)},
\hspace{2mm}R_\infty=\bigoplus_{i=0}^{d-1}P_i^{(\aleph_0)}.
$$
Consider any choices of complements in Theorem~\ref{thm:descent}. Write $M_Z=P\oplus S_0^{(\kappa)}$, allowing $P=0=\kappa$ when $M_Z=0$. Countable absorption gives $Z\oplus M_Z\cong Z\oplus P$. Hence $Z\oplus P$ belongs to $\B(M_-)$. The sum of countably many copies of \eqref{eq:cyclic-projectives}, together with a split sequence on $P$, gives
$$
0\longrightarrow Z\oplus P
\longrightarrow R_\infty\oplus P\oplus P
\longrightarrow Z\oplus P\longrightarrow0.
$$
Its middle term is a nonzero projective object. Extension closure forces it into $\B(M_-)\cap\mathcal C$, but it does not belong to $\M_d$. Thus \eqref{eq:descent} fails for every choice, proving nonrealizability.
\end{proof}

\begin{remark}
For $d=1$, Question~1 has an affirmative answer because an exact category is a $1$-cluster tilting subcategory of itself. For $d\geq2$, weak idempotent completeness is sufficient but is not necessary for realizability. Kvamme \cite[Example~8.4]{Kvamme} shows that the category of vector spaces whose dimension is finite and either zero or at least two, with its split exact structure, is $d$-cluster tilting in itself. Theorem~\ref{thm:descent} detects the additional obstruction imposed by extension closure.
\end{remark}

\subsection{The cubic realization criterion and Question 2}\label{sec:question2}

Question~2 asks whether every weakly idempotent complete $(d+2)$-angulated category is realizable. We give a concrete necessary and sufficient condition for all $4$-angulations of a fixed additive category. Throughout this subsection, $R=\mathbb F_2[x]/(x^3)$. Since $R$ is local, every object of $\proj R$ is free, and we use the objects $R^n$ with their usual matrix coordinates. For $e\in\mathbb F_2$, put $\sigma_e(x)=x+ex^2$ and let $\Sigma_e$ fix free modules and apply $\sigma_e$ entrywise to morphism matrices. Consider the following sequences, specified by their four differentials
\begin{equation}\label{eq:cubic-angles}
A=(x,x^2,x,x^2),
\hspace{2mm}B_e=(x^2,x,x^2,x+ex^2).
\end{equation}
Every term is $R$, and the last map has target $\Sigma_eR$. Let $\Theta_e$ consist of their finite direct sums with contractible $4$-$\Sigma_e$-periodic complexes, and all sequences isomorphic to these sums.

\begin{theorem}[The cubic realization criterion]\label{thm:cubic-classification}
Up to natural isomorphism, every additive autoequivalence of $\proj R$ is one of $\Sigma_0,\Sigma_1$. For each of these suspensions, $\Theta_e$ is the unique $4$-angulation. Moreover,
$$
(\proj R,\Sigma_e,\Theta_e)\text{ is realizable}
\hspace{2mm}\Longleftrightarrow\hspace{2mm} e=0.
$$
\end{theorem}

The theorem gives a necessary and sufficient condition within this family. We first construct the two $4$-angulations, then derive the suspension constraint forced by any realization, and finally construct a realization for the trivial twist.

\begin{proposition}\label{prop:cubic-angulation}
The triple $(\proj R,\Sigma_e,\Theta_e)$ is an idempotent complete $4$-angulated category for each $e\in\mathbb F_2$.
\end{proposition}
\begin{proof}
We use the criterion of Lin \cite[Section~3.3 and Theorem~3.9]{Lin}. It requires closure under periodic translation and homotopy equivalence, density of the cycle functor, and strong fullness. The last condition means that every map between cycles lifts to a periodic chain map whose cone belongs to the proposed class. We verify these conditions for $\Theta_e$. The category $\modu R$ of finitely generated $R$-modules is Frobenius, since $R$ is injective as a module over itself. We write $\ann(a)=\{r\in R:ra=0\}$ for the annihilator of $a\in R$. The identities $\ann(x)=(x^2)$ and $\ann(x^2)=(x)$ imply that the complexes in \eqref{eq:cubic-angles} are exact. The left rotation of $A$ is $B_e$, and the left rotation of $B_e$ is isomorphic to $A$, with comparison components $(1,1,1,1+ex)$. Thus $\Theta_e$ is closed under translation.

Unit entries in a periodic differential can be eliminated, giving a minimal complex and a contractible complex. The elimination across the period boundary is performed together with its image under $\Sigma_e$. A homotopy equivalence between minimal complexes is an isomorphism because reduction modulo $(x)$ makes all differentials zero, so its components are invertible modulo $(x)$ and hence invertible over $R$. It follows that $\Theta_e$ is closed under periodic homotopy equivalence. Its two basic minimal complexes have local endomorphism rings, since the four constant terms of an endomorphism coincide and the ideal of endomorphisms with zero constant terms is nilpotent. This also proves closure under summands.

Let $Z$ take the kernel of the first differential, and put $L=R/(x)$ and $N=R/(x^2)$. Then $Z(A)=(x^2)\cong L$ and $Z(B_e)=(x)\cong N$. A contractible complex $D(P)$ with terms $(P,0,0,\Sigma_eP)$ and last differential $1_{\Sigma_eP}$ has $Z(D(P))=P$. Every finite $R$-module is a sum of $L,N,R$, so $Z$ is dense.

Let $a:L\to N$ send $1$ to $x$, and let $b:N\to L$ be the quotient. They lift respectively to periodic maps
$$
f=(1,x,1,x):A\longrightarrow B_e,
\hspace{2mm}g=(x,1,x,1):B_e\longrightarrow A.
$$
For $f$, the chain map identities are the commutativity of
$$
\xymatrix@C=25pt@R=18pt{
R\ar[r]^-x\ar[d]_-1&R\ar[r]^-{x^2}\ar[d]_-x&R\ar[r]^-x\ar[d]_-1&R\ar[r]^-{x^2}\ar[d]_-x&\Sigma_eR\ar[d]^-1\\
R\ar[r]_-{x^2}&R\ar[r]_-x&R\ar[r]_-{x^2}&R\ar[r]_-{x+ex^2}&\Sigma_eR.
}
$$
The verification for $g$ is the same, with the two rows interchanged and components $(x,1,x,1)$.
Multiplication by $x$ on $N$ lifts to the map $(x,0,0,x+ex^2)$ on $B_e$, which is homotopic to zero. Maps of cycles factoring through projective modules lift through the contractible complexes $D(P)$. For these lifts, we extend to the initial term using injectivity, or lift across the last differential using projectivity. Such lifts are homotopic to zero by periodic homotopies. These observations prove fullness of $Z$ on all finite direct sums.

We verify the two nontrivial cones explicitly. With degrees numbered $0,1,2,3$, the cone of $\varphi:C\to D$ has differentials
$$
M_i=\left(\begin{array}{cc}d^C_{i+1}&0\\\varphi_{i+1}&d^D_i\end{array}\right) (0\leq i<3),
\hspace{2mm}
M_3=\left(\begin{array}{cc}\sigma_e(d^C_0)&0\\\sigma_e(\varphi_0)&d^D_3\end{array}\right).
$$
For $f$, use old coordinates equal to $Q_i$ times new coordinates, where
$$
Q_0=Q_2=\left(\begin{array}{cc}x&1\\1&0\end{array}\right),
\hspace{2mm}Q_1=\left(\begin{array}{cc}1&x\\0&1\end{array}\right),
\hspace{2mm}Q_3=\left(\begin{array}{cc}1&x+ex^2\\0&1\end{array}\right).
$$
The new differentials $Q_{i+1}^{-1}M_iQ_i$, with $Q_4=\sigma_e(Q_0)$, are
$$
\operatorname{diag}(0,x),\hspace{2mm}
\operatorname{diag}(1,x^2),\hspace{2mm}
\operatorname{diag}(0,x),\hspace{2mm}
\operatorname{diag}(1,x^2).
$$
Thus $\Cone(f)$ is $A$ plus a contractible complex. For $g$, take
$$
Q_0=Q_2=\left(\begin{array}{cc}1&x\\0&1\end{array}\right),
\hspace{2mm}Q_1=\left(\begin{array}{cc}x&1\\1&0\end{array}\right),
\hspace{2mm}Q_3=\left(\begin{array}{cc}x+ex^2&1\\1&0\end{array}\right).
$$
The new differentials are
$$
\operatorname{diag}(1,x^2),\hspace{2mm}
\operatorname{diag}(0,x),\hspace{2mm}
\operatorname{diag}(1,x^2),\hspace{2mm}
\operatorname{diag}(0,x+ex^2).
$$
Hence $\Cone(g)$ is $B_e$ plus a contractible complex.

To pass from these two calculations to arbitrary finite direct sums, use the stable module category $\underline{\modu}R$, whose morphisms are module homomorphisms modulo those factoring through projective modules. In this category, the endomorphism rings of $L,N$ are $\mathbb F_2$, the morphism spaces between $L$ and $N$ in the two directions are generated by $a,b$, and both composites are zero. Indeed, $ba=0$, while $ab=x_N$ is multiplication by $x$ on $N$ and factors through the free module $R$. The radical therefore has square zero. Eliminate identity blocks from an arbitrary stable morphism between sums of $L,N$. The remaining two rectangular matrices, in the two opposite directions, can be reduced independently over $\mathbb F_2$. The result is a sum of identities, zero maps, $a$ and $b$.

The stable changes of basis lift to actual module automorphisms, since the ideal of maps factoring through projectives on these sums has square zero. Fullness lifts these automorphisms to periodic chain maps. They are chain isomorphisms because the minimal periodic resolutions are successive injective envelopes of their cycles, so a cycle isomorphism induces an isomorphism at each term. Lift the reduced morphism by identities, zero maps, $f$ and $g$. Its cone belongs to $\Theta_e$ by the computations above. Restore the chain isomorphisms. The restored cycle map differs from the prescribed map by one factoring through a projective module. The lifts constructed above are homotopic to zero and correct this discrepancy. Bergh, Jasso and Thaule \cite[Lemma~2.1(2)]{BJT} show that homotopic periodic maps have isomorphic cones, so the corrected lift has its cone in $\Theta_e$ as well. Projective cycle summands are handled by $D(P)$ in the same way. Thus $Z$ is strongly full in every finite rank, and Lin's criterion proves the proposition.
\end{proof}

We next exclude all triangulated realizations when $e=1$. The argument uses finite abelian groups and does not assume that the ambient category is linear over $\mathbb F_2$.

For an additive category $\mathcal D$, its radical $\rad\mathcal D$ consists of the maps $f:U\to V$ such that $1_U-gf$ is invertible for every $g:V\to U$. A Krull--Schmidt category is one in which every object is a finite sum of objects with local endomorphism rings. Between indecomposable objects, the nonzero classes in $\rad\mathcal D/\rad^2\mathcal D$ are the irreducible maps. In the finite categories below, the radical is nilpotent. These descriptions let us work with finite abelian morphism groups rather than assuming a scalar field.

\begin{lemma}\label{lem:cubic-four-objects}
Suppose that $(\proj R,\Sigma_1,\Theta_1)$ has a realization in $(\T,[1])$. Let $X$ correspond to $R$, and set
$$
Y=X[1],\hspace{2mm}U=\Cone(x:X\to X),
\hspace{2mm}V=\Cone(x^2:X\to X).
$$
These are exactly the four isomorphism classes of indecomposable objects of $\T$. The suspension interchanges $X,Y$ and fixes $U,V$. The matrix of logarithms of the orders of morphism groups, with rows giving sources, is
\begin{equation}\label{eq:cubic-hom}
C=(\log_2|\Hom(T_i,T_j)|)_{ij}
=\left(\begin{array}{cccc}3&0&1&2\\0&3&1&2\\1&1&2&2\\2&2&2&4\end{array}\right).
\end{equation}
Every indecomposable has residue division ring $\mathbb F_2$.
\end{lemma}
\begin{proof}
A right $\add X$-approximation, completed to a triangle, presents every object as a cone of a map between objects of $\add X$. Indeed, the approximation and rigidity force the first term into $\add X$ by the $2$-cluster tilting equality. Smith reduction over $R$ reduces its matrix to blocks $1,x,x^2,0$. Thus every object is a finite direct sum of $X,Y,U,V$.

For $f=x$ or $x^2$, let $C_f$ be its chosen cone. The first and third maps of the corresponding angle in \eqref{eq:cubic-angles} are both $f$. Comparing its last supporting triangle with the rotated cone triangle gives an isomorphism of triangles
$$
\xymatrix@C=24pt@R=20pt{
C_f\ar[r]\ar[d]_-{\sim}&X\ar[r]^-f\ar@{=}[d]&X\ar[r]\ar@{=}[d]&C_f[1]\ar[d]^-{\sim}\\
C_f[-1]\ar[r]&X\ar[r]_-f&X\ar[r]&C_f.
}
$$
Thus $U[1]\cong U$ and $V[1]\cong V$. Also $X[2]\cong X$ and rigidity gives $\Hom(X,Y)=\Hom(Y,X)=0$.

For $f,g\in\{x,x^2\}$, write $C_f,C_g$ for their cones. Applying the two Hom exact sequences gives
$$
0\longrightarrow\Coker\bigl(\ann(g)\xrightarrow{f}\ann(g)\bigr)
\longrightarrow\Hom(C_f,C_g)
\longrightarrow\Hom_R(R/(f),R/(g))\longrightarrow0.
$$
Together with $\Hom(X,C_g)=R/(g)$ and $\Hom(Y,C_g)\cong\ann(g)$, this gives \eqref{eq:cubic-hom} by counting orders.

The epimorphism $\End(C_f)\to\End_R(R/(f))$ has nilpotent kernel. More explicitly, if $q_f:C_f\to X[1]$ is the cone map, each kernel element is $r_sq_f$, where $s\in\ann(f)$ and $q_fr_s=s[1]$. There is no further quotient since $f\ann(f)=0$. Multiplication corresponds to multiplication in $\ann(f)$, which is nilpotent. The quotient $R/(f)$ is local, so $\End(C_f)$ is local with residue field $\mathbb F_2$. Finally, the four objects are distinguished by their $\Hom(X,-)$ modules $R,0,L,N$. Their local endomorphism rings and the description of objects as direct sums prove the claim.
\end{proof}

\begin{theorem}\label{thm:q2-counterexample}
The $4$-angulated category $(\proj R,\Sigma_1,\Theta_1)$ has no triangulated realization.
\end{theorem}
\begin{proof}
Assume a realization exists, and use Lemma~\ref{lem:cubic-four-objects}. Put $G=X\oplus Y\oplus U\oplus V$ and $\Gamma=\End(G)$. This is a finite ring, and evaluation at $G$ identifies $\modu\T$ with finitely generated right $\Gamma$-modules. Choose an integer $m\geq2$ with $m\Gamma=0$, and put $k_0=\mathbb Z/m\mathbb Z$. The category $\T=\add G$ is automatically linear over the commutative Artin ring $k_0$, with morphism groups of finite length. Its character duality
$$
D=\Hom_{\mathbb Z}(-,\mathbb Q/\mathbb Z)
$$
is the Matlis duality on finite $k_0$-modules. This allows us to use results over an Artin ring without imposing linearity over a field.

The category $\modu\T$ is Frobenius by Geiss, Keller and Oppermann \cite[Proposition~1.5(b)]{GKO}. Since $\T$ is Krull--Schmidt and idempotent complete, its functors which are both projective and injective are representable. Character duality sends finitely generated projective left $\Gamma$-modules to injective right $\Gamma$-modules. Consequently, $D\Hom(Z,-)$ is representable for every $Z$, and the dual assertion holds in the opposite category. Chen \cite[Proposition~A.1]{Chen} therefore gives a Serre autoequivalence $F$ with natural isomorphisms
$$
D\Hom(Z,W)\cong\Hom(W,FZ).
$$
The matrix \eqref{eq:cubic-hom} is symmetric and has distinct columns. Comparison of orders shows that $F$ fixes all four indecomposable isomorphism classes.

We use Auslander--Reiten triangles in the sense recalled by Chen \cite[Section~2, immediately before Proposition~2.8]{Chen}. Their second maps are right almost split, which means that they are not retractions and every non-retraction to the final indecomposable object factors through them. The first maps satisfy the dual condition. Chen \cite[Proposition~2.8]{Chen} gives, for every indecomposable $Z$, a triangle
$$
\tau Z\longrightarrow E_Z\longrightarrow Z\xrightarrow{\eta_Z}FZ,
\hspace{2mm}\tau=[-1]\circ F.
$$
Its boundary is nonzero and annihilates non-retractions into $Z$ and non-sections out of $FZ$. Here $\tau$ interchanges $X,Y$ and fixes $U,V$.

For $Z\in\{X,Y,U,V\}$, let $e_Z$ be the corresponding standard basis vector of $\mathbb Z^4$ and let $m_Z$ record the multiplicities of these four objects in $E_Z$. Apply $\Hom(W,-)$ for each indecomposable $W$. The images of the two almost vanishing boundary maps have order two precisely for $W\cong Z$ and $W\cong\tau Z$, respectively. Taking logarithms of orders in the resulting exact sequence yields
$$
Cm_Z=Ce_{\tau Z}+Ce_Z-e_{\tau Z}-e_Z.
$$
Since $\det C=12$, these equations determine
$$
E_X=E_Y=E_U=V,
\hspace{2mm}E_V=X\oplus Y\oplus U.
$$
Thus the only irreducible maps run from $V$ to one of $X,Y,U$ or in the opposite direction. Each corresponding space of irreducible maps has dimension one over $\mathbb F_2$, and there are no irreducible endomorphisms. Choose the components of the two maps in the Auslander--Reiten triangle ending at $V$, and denote them by $v_i:V\to i$ and $u_i:i\to V$. Put
\begin{equation}\label{eq:cubic-mesh}
a=u_Xv_X,\hspace{2mm}b=u_Yv_Y,\hspace{2mm}c=u_Uv_U,
\hspace{2mm}a+b+c=0.
\end{equation}
Orthogonality of $X,Y$ gives $ab=ba=0$.

The radical of $\End(U)$ has a single nonzero element $t$, which is its almost vanishing map. It annihilates radical maps on both sides. Thus, writing $v_Uu_U=\lambda t$, one has
$$
c^2=0,\hspace{2mm}cu_U=0,\hspace{2mm}v_Uc=0.
$$
Every arrow incident with $X$ or $Y$ is killed by two. The same holds for the arrows incident with $U$, since $2\id_U$ is either zero or $t$. The radical $J$ of the finite ring $\Gamma$ is nilpotent, and the six arrows span $J/J^2$. Successively expanding modulo powers of $J$ shows that every radical map is a sum of paths of positive length in the six arrows. It follows that $2J=0$. All subsequent path calculations therefore take place over $\mathbb F_2$, even if some identity maps have additive order four.

From \eqref{eq:cubic-mesh} and $ab=ba=c^2=0$, we obtain
$$
a^2=b^2=:z,\hspace{2mm}a^3=b^3=0.
$$
All closed paths at $V$ reduce to combinations of $a,b,z$. Since its endomorphism radical has order eight, these are a basis and $z\ne0$. Similarly, $r=v_Xu_X$ and $s=v_Yu_Y$ generate the radicals of $\End(X)$ and $\End(Y)$, respectively. In particular, $r^2,s^2\ne0$ and $r^3=s^3=0$.

Path reduction and the orders in \eqref{eq:cubic-hom} give the following bases.
$$
\begin{array}{c|c@{\hspace{7mm}}c|c}
\Hom(X,V)&u_X,au_X&\Hom(V,X)&v_X,v_Xa\\
\Hom(Y,V)&u_Y,bu_Y&\Hom(V,Y)&v_Y,v_Yb\\
\Hom(U,V)&u_U,au_U&\Hom(V,U)&v_U,v_Ua.
\end{array}
$$
For example, $cu_U=0$ and $c=a+b$ give $bu_U=au_U$. Multiplying this equality by $a$ gives $a^2u_U=abu_U=0$, so $zu_U=0$. Every path from $U$ to $V$ therefore reduces to a linear combination of $u_U$ and $au_U$. Both must be independent because that group has order four. The Serre pairing further forces $v_Uau_U=t\ne0$. Otherwise the nonzero map $au_U$ would have zero composite with every map $V\to U$, contradicting the perfect pairing with $FU\cong U$.

If $v_Uu_U=\lambda t$, replace
$$
v_U\ \text{by }v_U+\lambda v_Ua,
\hspace{2mm}v_X\ \text{by }v_X+\lambda v_Xa.
$$
Then $v_Uu_U=0$, while $a,c$ both change by $\lambda z$, so the mesh relation is preserved. All the other relations and bases above remain valid. We may hence assume
\begin{equation}\label{eq:cubic-normalization}
v_Uu_U=0,\hspace{2mm}v_Uau_U=t\ne0,
\hspace{2mm}a+b+c=0.
\end{equation}

Choose identifications for the action of $[1]$ on the four objects. Since the irreducible spaces have residue field $\mathbb F_2$, the bases above imply that there are $\alpha,\beta,\gamma,\delta,\epsilon,\zeta\in\mathbb F_2$ with
$$
\begin{aligned}
u_X[1]&=u_Y+\alpha bu_Y,&v_X[1]&=v_Y+\beta v_Yb,\\
u_Y[1]&=u_X+\gamma au_X,&v_Y[1]&=v_X+\delta v_Xa,\\
u_U[1]&=u_U+\epsilon au_U,&v_U[1]&=v_U+\zeta v_Ua.
\end{aligned}
$$
Apply $[1]$ to the first equality of \eqref{eq:cubic-normalization}. Since $a^2u_U=0$, it gives $(\epsilon+\zeta)t=0$, hence $\epsilon+\zeta=0$. Moreover,
$$
a[1]=b+(\alpha+\beta)z,\hspace{2mm}
b[1]=a+(\gamma+\delta)z,\hspace{2mm}
c[1]=c+(\epsilon+\zeta)z.
$$
Applying $[1]$ to the mesh relation gives $\alpha+\beta+\gamma+\delta=0$. Finally,
$$
r[1]=s+(\alpha+\beta)s^2,
\hspace{2mm}s[1]=r+(\gamma+\delta)r^2,
$$
and therefore $r[2]=r$. Thus $[2]$ acts identically on $\End(X)$.

A $4$-angulated equivalence must identify this action with $\sigma_1$. But the only radical generators of $R$ are $x$ and $x+x^2$, and $\sigma_1(r)=r+r^2\ne r$ for either generator. Changing object identifications only conjugates the action on the endomorphism ring, and $R$ is commutative. This is the required contradiction.
\end{proof}

\begin{proof}[Proof of Theorem~\ref{thm:cubic-classification}]
There is only one indecomposable projective, and its ring automorphisms send $x$ to $x$ or $x+x^2$. This gives the assertion about autoequivalences. In any $4$-angulation with suspension $\Sigma_e$, complete $x:R\to R$ to an angle and split off the contractible part. Its cycle is the simple module $R/(x)$. Successive minimal injective terms are all $R$, since the kernels alternate between the ideals $(x)$ and $(x^2)$. After changing bases, exactness therefore makes the differentials $x,x^2,ux,x^2$ for a unit $u\in R$. Every unit of $R$ has constant term one, so $ux^2=x^2$. Multiplying the fourth basis by $u$ removes the unit in the third differential without changing the last differential. The resulting angle is $A$. Rotation gives $B_e$. Proposition~\ref{prop:cubic-angulation} and the inclusion criterion of Geiss, Keller and Oppermann \cite[Proposition~1.5(c)]{GKO} now give uniqueness.

For existence when $e=0$, write $R^e=R\otimes_{\mathbb F_2}R^{\rm op}$ for the enveloping algebra and put
$$
R^e=\mathbb F_2[x,y]/(x^3,y^3),
\hspace{2mm}u=x+y,\hspace{2mm}v=x^2+xy+y^2.
$$
Multiplication by $u$ has image of dimension six, and multiplication by $v$ has image of dimension three. Since $uv=0$, the complex
$$
\cdots\xrightarrow{u}R^e\xrightarrow{v}R^e
\xrightarrow{u}R^e\xrightarrow{\mu}R\longrightarrow0
$$
is exact, where $\mu(x)=\mu(y)=x$. The ideal $vR^e$ has basis $v,xv,x^2v$, and $x,y$ act identically on it. Writing $\Omega$ for the syzygy in a projective bimodule resolution, we obtain $\Omega^2_{R^e}R\cong R$ and hence $\Omega^4_{R^e}R\cong R$. Jasso and Muro \cite[Theorem~5.1.9]{JM} give an algebraic triangulated realization with $d=2$ and with $[2]$ inducing the identity. Its $4$-angulation must be $\Theta_0$ by uniqueness. The case $e=1$ is excluded by Theorem~\ref{thm:q2-counterexample}.
\end{proof}

\begin{corollary}\label{cor:q2-answer}
Question~2 has a negative answer for $d=2$. The category $(\proj R,\Sigma_1,\Theta_1)$ fails the necessary suspension condition in Theorem~\ref{thm:cubic-classification}, whereas $(\proj R,\Sigma_0,\Theta_0)$ satisfies it and is realizable.
\end{corollary}
\begin{proof}
This follows from Proposition~\ref{prop:cubic-angulation} and Theorem~\ref{thm:cubic-classification}.
\end{proof}

\subsection{The comparison criterion and Question 3}\label{sec:question3}

Question~3 asks whether equivalent $(d+2)$-angulated cluster tilting subcategories must have triangle equivalent ambient categories. By Theorem~\ref{thm:unmarked}, it suffices to construct two realizations of the same $(d+2)$-angulated category with inequivalent underlying additive categories. This concerns the ambient category itself, whereas Jasso and Muro \cite[Section~5.5]{JM} discuss the uniqueness of dg enhancements of a fixed triangulated category.

The two rings in Proposition~\ref{prop:dual-numbers} occur in the triangulations constructed by Muro, Schwede and Strickland \cite[Theorem~1 and Remark~8]{MSS} on finitely generated free modules over $\mathbb Z/4$ and over the dual numbers in characteristic two. We will vary the endomorphism rings of certain indecomposable objects while preserving the radical compositions and the induced $5$-angulation. The bijection used to transfer the triangulation need not be additive. We first prove a lemma on periodic complexes that makes this transfer possible.

For the next two lemmas, let $\A_0,\A_1$ be Krull--Schmidt additive categories with the same finite set of indecomposable labels and chosen coordinates for finite direct sums. Let $J_\nu$ be their nilpotent radical ideals, and let $I_\nu\subseteq J_\nu$ be ideals satisfying $I_\nu J_\nu=J_\nu I_\nu=0$. Suppose additive autoequivalences $[1]$ have the same object action, preserve $I_\nu$, and there are bijections
$$
\phi:\A_0(A,B)\longrightarrow\A_1(A,B)
$$
with the following properties, also for matrices of every finite size.
\begin{enumerate}
\item They preserve zero, identities, the matrices for direct sum inclusions and projections, and matrix blocks, and identify the two radical ideals and the two ideals $I_\nu$.
\item If $r\in J_0$, then $\phi(f+r)=\phi(f)+\phi(r)$. If at least one factor of a composite is in $J_0$, then $\phi(gf)=\phi(g)\phi(f)$.
\item Modulo $I_\nu$, they induce an additive isomorphism of categories, and they commute with $[1]$.
\end{enumerate}
We use complexes of period three with respect to $[1]$, as in Section~\ref{sec:realization}. A complex is minimal if all its differentials belong to the radical. Applying $\phi$ to a minimal complex gives a complex, because it preserves every composite involving its differentials. The same observation applies to morphisms between minimal complexes.

\begin{lemma}[Periodic elimination]\label{lem:periodic-elimination}
Let $X,Y$ be minimal complexes of period three with respect to $[1]$ in $\A_0$. Suppose that $\psi:X\to Y$ is a periodic chain map and that, in each degree of one period, there are decompositions
$$
X_i=U_i\oplus X'_i,\hspace{2mm} Y_i=U_i\oplus Y'_i,\hspace{2mm}
\psi_i=\left(\begin{array}{cc}1_{U_i}&0\\0&\rho_i\end{array}\right),
\hspace{2mm} \rho_i\in J_0.
$$
Then $\Cone(\psi)$ and $\Cone(\phi(\psi))$ split, as periodic complexes, into contractible parts and minimal parts $M_0,M_1$ satisfying
\begin{equation}\label{eq:periodic-cone-transfer}
M_1\cong\phi(M_0).
\end{equation}
\end{lemma}
\begin{proof}
The second hypothesis implies that $\phi$ is additive on $J_0$ and preserves negatives there. For a nilpotent $r\in J_0(A,A)$, its finite geometric series therefore gives
$$
\phi((1+r)^{-1})=(1+\phi(r))^{-1}.
$$
For any morphism $h$, and radical endomorphisms $r,s$ of its source and target, respectively, one also has
\begin{equation}\label{eq:radical-basis-change}
\phi((1+s)h(1+r))=(1+\phi(s))\phi(h)(1+\phi(r)).
\end{equation}
Indeed, first expand $h(1+r)=h+hr$. The correction $hr$ is radical, so both the addition and the product are preserved. Applying the same argument on the left proves \eqref{eq:radical-basis-change}. Thus all changes of basis congruent to the identity modulo the radical, and their inverses, transfer exactly, even when $h$ itself is not radical.

The cone in degree $i$ is $X_{i+1}\oplus Y_i$, with differential
$$
D_i=\left(\begin{array}{cc}
-d^X_{i+1}&0\\
\psi_{i+1}&d^Y_i
\end{array}\right).
$$
Its image under $\phi$ is the corresponding differential of $\Cone(\phi(\psi))$. Modulo $J_0$, the only nonzero blocks are the identities from the copy of $U_i$ in $X_i$, in degree $i-1$, to the copy in $Y_i$, in degree $i$. These pairs occupy distinct direct sum positions. This remains true when some of the labels $U_i$ are isomorphic.

We cancel these pairs one at a time. Reordering summands only permutes matrix blocks, so this operation also commutes with $\phi$. Suppose a remaining pair occurs in a differential written as
$$
D=\left(\begin{array}{cc}u&a\\b&c\end{array}\right):
U\oplus V\longrightarrow U\oplus W,
\hspace{2mm} u=1_U+r.
$$
The blocks $r,a,b$ are radical. Other identity pairs, if present, occur inside $c$. Define
$$
L=\left(\begin{array}{cc}u^{-1}&0\\-bu^{-1}&1\end{array}\right),
\hspace{2mm}
R=\left(\begin{array}{cc}1&-u^{-1}a\\0&1\end{array}\right).
$$
Both matrices and their inverses are congruent to the identity modulo the radical, and
$$
LDR=\left(\begin{array}{cc}1&0\\0&c-bu^{-1}a\end{array}\right).
$$
In other words, we have a commutative square
$$
\xymatrix@C=54pt@R=23pt{
U\oplus V\ar[r]^-D\ar[d]_-{R^{-1}}&U\oplus W\ar[d]^-L\\
U\oplus V\ar[r]_-{\operatorname{diag}(1,c-bu^{-1}a)}&U\oplus W.
}
$$
Apply $R^{-1}$ in the source degree and $L$ in the target degree as changes of coordinates for the entire complex. Its adjacent differentials change accordingly. The equations $D_iD_{i-1}=0$ and $D_{i+1}D_i=0$ then force the component entering the first copy of $U$ and the component leaving the second copy to be zero. Hence the identity $U\to U$ splits off as a contractible summand.

All these operations are preserved by \eqref{eq:radical-basis-change}. In particular, the Schur correction $bu^{-1}a$ belongs to the radical, and
$$
\phi(c-bu^{-1}a)=
\phi(c)-\phi(b)\phi(u)^{-1}\phi(a).
$$
Deleting the two isolated summands also commutes with $\phi$, by the hypothesis on matrix blocks. Since the coordinate changes are the identity modulo the radical, the other identity pairs remain disjoint modulo the radical. Thus the same argument applies at the next step. This proves the induction, including the assertions about the pivot, its row and its column at every stage.

The induction is periodic. Whenever a change is made in degree $i$, make its image under $[q]$ in degree $i+3q$ for every integer $q$. The source and target degrees of a cancellation are distinct modulo three, so these assignments do not conflict. In particular, a pivot across the boundary of the chosen period is canceled together with all its translates. The hypothesis $\phi(f[1])=\phi(f)[1]$ makes the two systems of coordinate changes compatible at that boundary. The isolated contractible summands are removed with all their translates as well.

There are only three possible identity blocks $1_{U_i}$ in a period. After they have been canceled, all remaining differentials are radical. Every step was an isomorphism followed by removal of the same periodic contractible summand in both categories. The resulting periodic minimal parts therefore satisfy \eqref{eq:periodic-cone-transfer}.
\end{proof}

\begin{lemma}\label{lem:transfer}
Under the preceding hypotheses, if $\A_0$ is triangulated with suspension $[1]$, then so is $\A_1$. Its distinguished triangles are the isomorphic copies of sums of contractible triangles and the images under $\phi$ of minimal distinguished triangles in $\A_0$.
\end{lemma}
\begin{proof}
The quotient functors by $I_\nu$ reflect isomorphisms by Pirashvili \cite[Lemma~2.5.2]{Pirashvili}. Since $\phi$ induces an isomorphism on the quotient categories, it preserves and reflects invertibility. A periodic complex over either category splits into a minimal complex and a contractible complex by eliminating invertible entries. The minimal part is unique up to isomorphism because a homotopy equivalence between minimal complexes becomes degreewise invertible modulo the radical and is consequently degreewise invertible. These statements concern additive categories and do not require a triangulated structure.

The image of a minimal distinguished triangle is a complex and is Hom exact on both sides. Indeed, composition with any of its differentials is strictly preserved by $\phi$, and the bijections therefore preserve the kernels and images of these composition maps. Sequence isomorphisms between minimal complexes transfer in both directions, since their commutation equations contain radical differentials. The decomposition into minimal and contractible parts also proves closure of the proposed class under summands. More explicitly, the minimal parts of two complementary summands have direct sum isomorphic to the transferred minimal part. Transfer this sequence isomorphism back to $\A_0$ and use closure of distinguished triangles under summands there.

We verify triangle completion without treating $\phi$ as an additive functor. Every morphism is equivalent, by isomorphisms of source and target, to a sum of an identity and a radical map. Lift the radical part to $r$ in $\A_0$ and complete $r$ to a distinguished triangle. Split that triangle into a minimal part $M$ and a contractible part $C$. Since $r$ is radical, no identity block of $C$ can occur in its first differential. The first differential of $M\oplus C$ is therefore radical. Transfer $M$, replace the elementary contractible summands by the corresponding contractible triangles in $\A_1$, and use the images of the three decomposition isomorphisms as changes of coordinates. The first square still commutes, since both its horizontal maps are radical. Thus the resulting triangle starts in $\phi(r)$. Adding the identity part and undoing the original source and target changes completes any morphism in $\A_1$.

Rotation is preserved because $\phi$ preserves negatives in the radical, while rotations of contractible triangles are contractible. A square between minimal triangles transfers to $\A_0$, can be completed there, and transfers back. For squares involving a contractible triangle, identities and Hom exactness give the completion. Decomposing both triangles proves the morphism axiom in general.

It remains to prove the axiom for mapping cones, in the form of Geiss, Keller and Oppermann \cite[Section~1.1, axiom (F4) with $n=3$]{GKO}. Start with a morphism $f^0$ between two minimal triangles in $\A_0$. Choose isomorphisms $P_i,Q_i$ independently at each of the three degrees so that
$$
\psi_i^0=Q_i^{-1}f_i^0P_i
=\left(\begin{array}{cc}1_{U_i}&0\\0&\rho_i\end{array}\right),
\hspace{2mm}\rho_i\in J_0.
$$
Change the two triangles by these bases. Their differentials remain radical. The matrices $\phi(P_i),\phi(Q_i)$ give actual sequence isomorphisms after transfer. For example, if $\widetilde d_i=P_{i+1}^{-1}d_iP_i$ is a changed differential, the commutative square
$$
\xymatrix@C=38pt@R=20pt{
\widetilde X_i\ar[r]^-{\widetilde d_i}\ar[d]_-{P_i}&\widetilde X_{i+1}\ar[d]^-{P_{i+1}}\\
X_i\ar[r]_-{d_i}&X_{i+1}
}
$$
transfers to the commutative square
$$
\xymatrix@C=38pt@R=22pt{
\phi(\widetilde X_i)\ar[r]^-{\phi(\widetilde d_i)}\ar[d]_-{\phi(P_i)}&\phi(\widetilde X_{i+1})\ar[d]^-{\phi(P_{i+1})}\\
\phi(X_i)\ar[r]_-{\phi(d_i)}&\phi(X_{i+1}),
}
$$
where $\widetilde X_i$ denotes the object in the changed coordinates, and $\phi$ leaves the object labels unchanged. The second square commutes because $d_i$ and $\widetilde d_i$ are radical. The squares for $Q_i$ have the same form. Choose $P_{i+3}=P_i[1]$ and $Q_{i+3}=Q_i[1]$, so these are isomorphisms of periodic complexes. This argument does not identify $\phi(P_i^{-1})$ with $\phi(P_i)^{-1}$.

Apply Lemma~\ref{lem:periodic-elimination} to $\psi^0$ and its entrywise image $\psi^1$. If $\Cone(\psi^0)$ is distinguished, its minimal summand is a distinguished triangle in $\A_0$. Equation~\eqref{eq:periodic-cone-transfer} identifies the other minimal summand with its image under $\phi$. Hence $\Cone(\psi^1)$ belongs to the proposed class in $\A_1$.

Now let $a,b$ be the prescribed components of a commutative square between minimal triangles in $\A_1$. We must find the dotted morphism in
$$
\xymatrix@C=28pt@R=20pt{
A_1\ar[r]^-{d_1}\ar[d]_-a&A_2\ar[r]^-{d_2}\ar[d]_-b&A_3\ar[r]^-{d_3}\ar@{-->}[d]^-c&A_1[1]\ar[d]^-{a[1]}\\
B_1\ar[r]_-{d'_1}&B_2\ar[r]_-{d'_2}&B_3\ar[r]_-{d'_3}&B_1[1]
}
$$
such that the diagram commutes and its mapping cone belongs to the proposed class. Transfer the first square to $\A_0$ and choose $c^0$ there by the axiom for mapping cones. Write the resulting morphism as $f^0$, normalize it as above, transfer it and undo the changes of basis. This gives
$$
\chi_i=\phi(Q_i)\phi(\psi_i^0)\phi(P_i)^{-1},
$$
whose cone belongs to the proposed class. Put $f=(a,b,\phi(c^0))$, so $f_i=\phi(f_i^0)$. This is also a morphism of triangles, since their differentials are radical. If a bar denotes reduction modulo $I_\nu$, the third hypothesis gives
$$
\overline{\chi_i}
=\overline{\phi}\bigl(Q_i\psi_i^0P_i^{-1}\bigr)
=\overline{\phi}(f_i^0)
=\overline{f_i}.
$$
Thus $t_i=\chi_i-f_i$ belongs to $I_1(A_i,B_i)$ for every $i$. This is the only point where the nonadditivity of $\phi$ leaves an error, and that error lies in the ideal annihilating the differentials.

Since $I_1J_1=0$, one has $t_1d_3[-1]=0$. Hom exactness gives $h_1:A_2\to B_1$ with $t_1=h_1d_1$. Both $t_2d_1$ and $d'_1t_1$ vanish because $I_1$ annihilates the radical on both sides. The equation
$$
(t_2-d'_1h_1)d_1=0
$$
then gives $h_2:A_3\to B_2$ with $t_2-d'_1h_1=h_2d_2$. Thus
$$
\theta=(h_1d_1,\ h_2d_2+d'_1h_1,\ d'_2h_2)
$$
is homotopic to zero, with homotopy components $h_1,h_2$ and zero. Its first two components are $t_1,t_2$. Its final commutation equation follows from $d'_3d'_2=0$ and $d_1[1]d_3=0$, so it is a morphism of the periodic complexes. The morphism $\chi-\theta$ has the prescribed first two components and has cone isomorphic to that of $\chi$. That homotopic periodic maps have isomorphic cones follows from an additive matrix identity proved by Bergh, Jasso and Thaule \cite[Lemma~2.1]{BJT}. It does not use the axiom being proved.

Finally split arbitrary triangles into minimal and contractible parts. Complete the square between the minimal parts as above, and all other blocks by the morphism axiom already proved. By Bergh, Jasso and Thaule \cite[Lemma~2.1(1), (2)]{BJT}, maps involving a contractible periodic complex are homotopic to zero and homotopic maps have isomorphic cones. The resulting cone is therefore isomorphic to the distinguished cone of the minimal block plus contractible triangles. This proves the axiom for mapping cones in general, hence the octahedral axiom.
\end{proof}

Put $k=\mathbb F_2$ and $R_0=k[t]/(t^2)$. The standard $5$-angulation on $\proj R_0$ has identity suspension and basic angle $(t,t,t,t,t)$. Jasso and Muro \cite[Theorem~5.1.9]{JM} supply an algebraic realization $\T_0$ linear over $k$, with a $3\mathbb Z$-cluster tilting object $X$ and $\End(X)=R_0$. Here the required bimodule periodicity can also be seen directly. In $R_0^e=k[x,y]/(x^2,y^2)$, the kernel and image of multiplication by $x+y$ coincide, and this ideal is the diagonal bimodule $R_0$. The induced $5$-angulation is the stated one by Bergh, Jasso and Thaule \cite[Theorem~4.1]{BJT}.

\begin{lemma}\label{lem:six-objects}
The category $\T_0$ has exactly six indecomposable isomorphism classes, denoted $X_i=X[i]$ and $C_i=C[i]$, with $i\in\mathbb Z/3\mathbb Z$ and $C=\Cone(t:X\to X)$. The suspension cyclically permutes the two triples. With rows giving sources, its morphism groups are
$$
\begin{array}{c|cccccc}
&X_0&X_1&X_2&C_0&C_1&C_2\\\hline
X_0&R_0&0&0&k&0&k\\
X_1&0&R_0&0&k&k&0\\
X_2&0&0&R_0&0&k&k\\
C_0&k&k&0&R_0&k&k\\
C_1&0&k&k&k&R_0&k\\
C_2&k&0&k&k&k&R_0
\end{array}
$$
The diagonal entries specify rings.
\end{lemma}
\begin{proof}
Write the cone triangle as $X\xrightarrow{t}X\xrightarrow{a}C\xrightarrow{b}X[1]$. Its Hom sequences give $\Hom(C,X)=k$ with generator $c$ satisfying $ca=t$. Choose the three supporting triangles for the standard $5$-angle, and let $D=\Cone(c)$ be the middle cone. The last supporting triangle compares with the rotated cone triangle as follows.
$$
\xymatrix@C=27pt@R=20pt{
D\ar[r]\ar[d]_-{\sim}&X\ar[r]^-t\ar@{=}[d]&X\ar[r]\ar@{=}[d]&D[1]\ar[d]^-{\sim}\\
C[-1]\ar[r]_-{-b[-1]}&X\ar[r]_-t&X\ar[r]_-a&C.
}
$$
The vertical maps form an isomorphism of triangles. Thus $\Cone(c)\cong C[-1]$. Applying $[3]$ to the original cone triangle also gives $C[3]\cong C$.

For an arbitrary object $Y$, two successive right $\add X$-approximations give triangles
$$
Y_1\longrightarrow P_0\longrightarrow Y\longrightarrow Y_1[1],
\hspace{2mm}P_2\longrightarrow P_1\longrightarrow Y_1\longrightarrow P_2[1],
$$
where all $P_i\in\add X$. The first term $P_2$ of the second triangle belongs to $\add X$ by dimension shifting and the $3$-cluster tilting equality. Smith reduction of $P_2\to P_1$ gives $Y_1\cong X^r\oplus(X[1])^s\oplus C^t$.

The $(X[1])^s$ summand maps trivially to $P_0$ and contributes $(X[2])^s$ to its cone. The remaining map has the form
$$
(A,Bc):X^r\oplus C^t\longrightarrow X^m,
\hspace{2mm}A\in M_{m\times r}(R_0),\ B\in M_{m\times t}(k).
$$
Split off unit entries of $A$, leaving $A=tA_0$. Reduce $B$ to rank form. In a pivot row of $B$, use a source block change with entries $a:X\to C$ to eliminate $tA_0$ in that row, using $ca=t$. Reduce the remaining $A_0$ over $k$. Thus the map is a direct sum of $1_X,t,c$ and zero maps. Their cones are $0,C,C[-1]$ and the corresponding split cones. This proves the asserted list of objects without assuming a particular complex model for $\T_0$.

We spell out the Hom calculation. Applying $\Hom(X,-)$ and $\Hom(-,X)$ to the cone triangle, and using $\Hom(X,X[1])=\Hom(X,X[2])=0$, gives
$$
\begin{aligned}
(\Hom(X,C),\Hom(X[1],C),\Hom(X[2],C))&=(k,k,0),\\
(\Hom(C,X),\Hom(C,X[1]),\Hom(C,X[2]))&=(k,k,0).
\end{aligned}
$$
Multiplication by $t$ acts as zero on each of these spaces of dimension one. Applying $\Hom(C,-)$ to the cone triangle and its shifts therefore gives
$$
0\longrightarrow k\xrightarrow{a\circ-}\End(C)
\xrightarrow{b\circ-}k\longrightarrow0,
\hspace{2mm}\Hom(C,C[1])=k=\Hom(C,C[2]).
$$
The first injection sends $c$ to $ac$, so $ac\ne0$. Moreover, $(ac)^2=a(ca)c=atc=0$. The identity and $ac$ are linearly independent and span $\End(C)$, giving $\End(C)\cong R_0$. Applying powers of $[1]$ to these groups gives every entry of the displayed table. All six endomorphism rings are local. The vanishing positions against the three $X_i$ distinguish the six objects, completing the proof.
\end{proof}

For each of these six objects $W$, let $p_W$ be the unique nonzero element of its endomorphism radical. If $V\not\cong W$, its action on $\Hom(V,W)$ or $\Hom(W,V)$ is square zero and hence zero, since these spaces have dimension at most one. The ideal generated by all $p_W$ therefore annihilates the radical on both sides.

\begin{theorem}\label{thm:q3-counterexample}
There are triangulated categories $\A_{\mathrm{mix}}$ and $\A_4$ with the six object labels of Lemma~\ref{lem:six-objects}, the same suspension and the same morphism groups between distinct indecomposable objects, for which
$$
\begin{array}{c|cc}
&\End(X_i)&\End(C_i)\\\hline
\A_{\mathrm{mix}}&\mathbb Z/4&R_0\\
\A_4&\mathbb Z/4&\mathbb Z/4.
\end{array}
$$
In both categories, $\add(X_0)$ is $3\mathbb Z$-cluster tilting and induces the standard $5$-angulated category $(\proj\mathbb Z/4,\id)$. The two ambient categories are not additively equivalent. Consequently, Question~3 has a negative answer for $d=3$.
\end{theorem}
\begin{proof}
Starting from $\T_0$, replace the diagonal ring $R_0$ at all three $X_i$ by $\mathbb Z/4$, identifying $p_{X_i}$ with $2\id_{X_i}$. Either retain the diagonal rings at $C_i$, or make the same replacement there. Keep all radical maps and their compositions. These prescriptions define additive categories. The new relation $2\id_W=p_W$ is compatible with bilinearity since all radical maps are killed by two and $p_W$ annihilates the radical. Associativity on radical maps is inherited, while the remaining cases reduce to scalar multiplication at a vertex or its residue action on radical maps. Take all finite direct sums. Their generator rings are Artin rings with the six indicated local endomorphism rings, so these categories are idempotent complete and have the same six indecomposable classes.

For each changed endomorphism ring, define the set bijection
$$
\phi(a+bt)=a+2b\pmod4,
\hspace{2mm}a,b\in\mathbb F_2,
$$
and take the identity on all other morphism sets, extending entrywise to matrices. At a changed vertex, $\phi(1+1)=0$ whereas $\phi(1)+\phi(1)=2$, so $\phi$ is not an additive functor. Let $I$ be the ideal generated by $p_W$ at the changed indecomposable objects. The bijection nevertheless satisfies all the hypotheses preceding Lemma~\ref{lem:periodic-elimination}. The generator rings are Artin rings, so their radical ideals are nilpotent, and the preceding calculation gives $IJ=JI=0$. The bijection preserves addition when one summand is radical and composition when one factor is radical. Modulo $I$, it is both additive and multiplicative. These statements hold for matrices of every finite size, since all summands of a product with a radical factor are radical. The changed vertices are stable under $[1]$, which therefore lifts to an additive autoequivalence. The map on each nonzero morphism group between distinct indecomposable objects and on each $p_W$ is forced, since every such group has order two. Lemma~\ref{lem:transfer} supplies the asserted triangulated structures.

The Hom table shows that the simultaneous vanishings
$$
\Hom(X_0,Y[1])=\Hom(X_0,Y[2])=0
$$
hold exactly for $Y\in\add X_0$. The dual vanishings give the same subcategory. The finite morphism groups give left and right approximations by finite evaluation maps. Thus $\add X_0$ is $3$-cluster tilting. It is stable under $[3]$, whose action on $\End(X_0)=\mathbb Z/4$ is necessarily the identity. Bergh, Jasso and Thaule \cite[Theorem~4.1]{BJT} show that the resulting $5$-angulation is the unique standard one on $(\proj\mathbb Z/4,\id)$.

In $\A_{\mathrm{mix}}$, the nonzero object $C_0$ satisfies $2\id_{C_0}=0$. In $\A_4$, every nonzero object is a nonempty sum of indecomposables with endomorphism ring $\mathbb Z/4$, so twice its identity is nonzero. An additive equivalence preserves this property. Hence no such equivalence exists.
\end{proof}

\begin{corollary}\label{cor:algebraic-input}
Even an algebraic, idempotent complete $5$-angulated category over $\mathbb F_2$ with morphism spaces of finite dimension need not determine the ambient triangulated category up to triangle equivalence. For each $m\geq1$, such a category can have at least $m+1$ pairwise additively inequivalent realizations.
\end{corollary}
\begin{proof}
Retain the endomorphism rings $R_0$ at all $X_i$ and change only the endomorphism rings of the three $C_i$ to $\mathbb Z/4$. The same argument gives a triangulated category $\T_1$ with $\add X_0\simeq\proj R_0$ and the same standard $5$-angulation as in $\T_0$. All objects of $\T_0$ are killed by two, whereas $2\id_{C_0}\ne0$ in $\T_1$. For a product of $m$ copies of this $5$-angulated category, use
$$
\T_1^{\times r}\times\T_0^{\times(m-r)},
\hspace{2mm}0\leq r\leq m.
$$
They have exactly $3r$ indecomposable classes not killed by two, so are pairwise inequivalent. This is a lower bound, not an assertion that these products exhaust all realizations. The category $\T_1$ is not linear over $\mathbb F_2$. Thus this conclusion does not conflict with uniqueness theorems restricted to linear algebraic ambient categories, such as the uniqueness theorem of Jasso and Muro \cite[Theorem~5.1.6]{JM}.
\end{proof}

\begin{corollary}\label{thm:three-answers}
\begin{enumerate}
\item For each $d\geq2$, there is an essentially small $d$-exact category $\M_d$ which is not weakly idempotent complete and has no realization as a $d$-cluster tilting subcategory of an exact category.
\item Put $R=\mathbb F_2[x]/(x^3)$ and $\sigma(x)=x+x^2$. There is an idempotent complete $4$-angulated category $(\proj R,\Sigma_\sigma,\Theta_\sigma)$ which has no realization in any triangulated category.
\item The standard $5$-angulated category $(\proj\mathbb Z/4,\id)$ has two triangulated realizations whose underlying additive categories are not equivalent. The same failure of uniqueness occurs for the standard $5$-angulated category $(\proj\mathbb F_2[t]/(t^2),\id)$.
\end{enumerate}
\end{corollary}
\begin{proof}
The first assertion is Theorem~\ref{thm:q1-counterexample}, obtained by failure of the descent criterion. The second follows from Theorem~\ref{thm:cubic-classification}. The third is Theorem~\ref{thm:q3-counterexample} and Corollary~\ref{cor:algebraic-input}, where an additive invariant prevents the comparison required by Theorem~\ref{thm:unmarked}.
\end{proof}

The first example allows morphism spaces of infinite dimension. The second excludes arbitrary triangulated ambient categories. The additional realizations in the third need not be linear over the field of the given $5$-angulated category.

\vspace{3mm}

\noindent\textbf{Acknowledgements:}
Jing He is supported by the National Natural Science Foundation of China (Grant No. 12401045).

\vspace{3mm}
\noindent\textbf{Data Availability:}
Data sharing is not applicable to this article, as no datasets were generated or analysed during the current study.

\vspace{3mm}
\noindent\textbf{Conflict of Interests:}
The authors declare that they have no conflicts of interest.

\vspace{3mm}
\noindent{\bf Statement on AI:} The research program, principal ideas and strategy, and main mathematical constructions were conceived by the authors. ChatGPT (OpenAI) was used during paper preparation only as an auxiliary tool for exploratory mathematical discussion, locating relevant literature, checking intermediate arguments, and improving the exposition. All mathematical statements, proofs, and bibliographic references in the final manuscript were independently written or checked by the authors, who take full responsibility for the content.

\end{document}